\documentclass[11pt,reqno]{amsart}

\usepackage[T1]{fontenc}
\usepackage[utf8]{inputenc}
\usepackage{lmodern}
\usepackage{amsmath,amssymb,amsfonts,amsthm}
\usepackage{enumitem}
\usepackage{url}
\usepackage[margin=1.15in]{geometry}
\usepackage[colorlinks=true,linkcolor=blue,citecolor=blue,urlcolor=blue]{hyperref}

\hypersetup{pdftitle={Far-Field Decay of Saturn Ring Solutions in Nematic Liquid Crystals},
  pdfauthor={Yuchen Huang and Yong Yu}}

\makeatletter
\renewcommand{\subsection}{\@startsection{subsection}{2}{\z@}%
  {.9\baselineskip \@plus .3\baselineskip \@minus .2\baselineskip}%
  {.45\baselineskip}%
  {\centering\normalfont\bfseries}}
\makeatother

\numberwithin{equation}{section}

\newtheorem{theorem}{Theorem}[section]
\newtheorem{lemma}[theorem]{Lemma}
\newtheorem{proposition}[theorem]{Proposition}

\theoremstyle{definition}
\newtheorem{definition}[theorem]{Definition}

\theoremstyle{remark}
\newtheorem{remark}[theorem]{Remark}

\newcommand{\R}{\mathbb{R}}
\newcommand{\Szero}{\mathcal S_0}
\newcommand{\Ustar}{\mathcal U_*}
\newcommand{\Qinf}{Q_\infty}
\newcommand{\eps}{\varepsilon}
\newcommand{\dist}{\operatorname{dist}}
\newcommand{\tr}{\operatorname{tr}}
\newcommand{\Id}{I}
\newcommand{\norm}[1]{\left\lVert #1\right\rVert}
\newcommand{\abs}[1]{\left\lvert #1\right\rvert}
\newcommand{\ip}[2]{\left\langle #1,#2\right\rangle}
\newcommand{\diff}{\mathop{}\!\mathrm{d}}

\title[Far-field decay of Saturn ring solutions]{Far-Field Decay of Saturn Ring Solutions\\ in Nematic Liquid Crystals}
\author{Yuchen Huang}
\address{Department of Mathematics, The Chinese University of Hong Kong, Shatin, Hong Kong SAR, China}
\email{1155202952@link.cuhk.edu.hk}
\email{gentryhuang0403@gmail.com}
\author{Yong Yu}
\address{Department of Mathematics, The Chinese University of Hong Kong, Shatin, Hong Kong SAR, China}
\email{yongyu@cuhk.edu.hk}
\thanks{Y. Yu is partially supported by Hong Kong RGC grants 14303723, 14306622, and 14304821.}
\date{}

\begin{document}

\begin{abstract}
We study the far-field behavior of Landau--de Gennes $Q$-tensor configurations in the exterior of a spherical colloid with strong homeotropic anchoring. Alama, Bronsard and Lamy obtained an $O(|x|^{-1})$ bound on $\operatorname{dist}(Q,\mathcal U_*)$, where $\mathcal U_*$ is the vacuum manifold of the bulk potential, and suggested the corresponding tensorial estimate $|Q-Q_\infty|\lesssim |x|^{-1}$. We prove this estimate for finite-energy weak solutions satisfying $Q-Q_\infty\in D^{1,2}$. The proof uses local graph coordinates for $\mathcal U_*$ near $Q_\infty$ and measures the normal deviation from the local vacuum graph.

Under axial symmetry and reflection symmetry across the equatorial plane, we further obtain the fixed-$\varepsilon$ quadrupolar upper bound $|Q(x)-Q_\infty|\lesssim |x|^{-3}$. Finally, for a fixed finite number of equally spaced unit balls on a line, we prove a variational decoupling result as the separation tends to infinity. From every sequence of separations tending to infinity we extract a common subsequence along which minimizers converge near each particle to one-colloid minimizers and are globally $o(1)$-close in $L^\infty$ to the corresponding boundary-compatible cut-off superposition. For the full family, the distance to the set of such superpositions tends to zero. The only one-colloid far-field estimate used in the decoupling argument is the $O(|x|^{-1})$ bound.
\end{abstract}


\maketitle

\section{Introduction}\label{introduction}

\subsection{Background}
Nematic liquid crystals are characterized by long-range orientational order. At the continuum level this order may be modeled either by a director field or, more generally, by a Landau--de Gennes $Q$-tensor. The tensorial description is indispensable near defects, since it allows biaxiality and loss of uniaxial order at the defect core; it is also a natural setting for variational and elliptic PDE methods \cite{de1993physics,ball2017mathematics,majumdar2010landau}. Colloidal dispersions in nematic liquid crystals provide a particularly rich class of examples, both experimentally and mathematically, because the anchoring imposed on the particle surfaces competes with the far-field alignment \cite{stark2001physics,muvsevivc2017liquid,poulin1997novel,musevic2006two,cryst14100885}.

A spherical colloid with homeotropic anchoring carries the topology of a radial hedgehog. In the exterior problem this topological constraint is compensated by defects in the nematic medium \cite{Mermin1979}. The two most familiar configurations are the hyperbolic hedgehog, which gives a dipolar pattern, and the equatorial Saturn-ring disclination loop, which gives a quadrupolar pattern. Saturn-ring defects were predicted and studied in the physics literature and have been observed experimentally around solid microspheres \cite{Terentjev1995,MondainMonval1999,gu2000observation,smalyukh2005optical,senyuk2024out}. They have also been analyzed in Landau--de Gennes theory, including rigorous constructions in appropriate symmetry classes \cite{AlamaBronsardLamy2016PRE,alama2021saturn}.

The far field of such configurations is closely tied to the interaction between separated colloids. A common physical description uses an electrostatic analogy, going back to the continuum theory of suspensions and later developed for nematic emulsions and colloidal defects \cite{BrochardDeGennes1970,lubensky1998topological}. In this picture, a Saturn ring produces a quadrupolar director distortion, and formal calculations predict algebraic interaction laws between well-separated particles \cite{eskandari2012interactions}. For $\mathbb S^2$-valued maps, Bronsard, Lamy, Stantejsky and Venkatraman \cite{bronsard2026interaction} obtained a rigorous expansion of the minimum Dirichlet energy in the small-particle limit. Here we establish tensorial far-field estimates for the Landau--de Gennes model and leave the expansion of the interaction energy open.

The mathematical starting point is the work of Alama--Bronsard--Lamy on minimizers of the Landau--de Gennes energy around a spherical colloid \cite{AlamaBronsardLamy2016}. They proved far-field convergence and the estimate
\begin{align*}
    \operatorname{dist}(Q(x),\mathcal U_*)\lesssim |x|^{-1},
\end{align*}
where $\mathcal U_*$ is the vacuum manifold of the bulk potential. In Remark~6 of \cite{AlamaBronsardLamy2016}, they suggested the stronger tensorial estimate
\begin{align*}
    |Q(x)-Q_\infty|\lesssim |x|^{-1}.
\end{align*}
The latter does not follow directly from the distance estimate, because the vacuum manifold has massless Goldstone directions: small distance to $\mathcal U_*$ controls only the normal deviation from the manifold, not the tangential drift along it.

Our first result proves this tensorial $O(|x|^{-1})$ estimate in the natural finite-energy far-field class. The key point is to replace the fixed tangent-normal splitting at $Q_\infty$ by local graph coordinates for $\mathcal U_*$ near $Q_\infty$. In these coordinates the true massive variable is the vertical error from the vacuum graph. It satisfies a massive elliptic inequality, while the Goldstone coordinate satisfies a Poisson equation whose source is controlled by the massive error. A bootstrap using Kato's inequality, exterior comparison principles, local elliptic estimates and Green's representation formula gives the desired tensorial decay.

The Saturn-ring symmetries lead to a further improvement. In the axially symmetric and equatorially reflected class, the monopole and dipole Goldstone modes vanish. A potential-theoretic moment cancellation argument then yields
\begin{align*}
    |Q(x)-Q_\infty|\lesssim |x|^{-3},
\end{align*}
which gives the quadrupolar upper bound for fixed $\varepsilon$. We do not assert that the quadrupole coefficient is nonzero. Finally, we consider a fixed finite number of equally spaced unit balls on a line as their separation tends to infinity. The proof of compactness does not use non-degeneracy of the one-colloid linearized operator, nor does it use the quadrupolar $O(|x|^{-3})$ estimate. It relies only on the one-colloid $O(|x|^{-1})$ decay, finite energy, and local elliptic compactness. Related variational and asymptotic problems for nematic colloids have been studied in different regimes, for instance in \cite{alouges2024convergence}.

\subsection{Notation and Definitions}
We use the one-constant Landau--de Gennes energy in the exterior of a spherical colloid. After nondimensionalization the particle radius is one. Let $B_1$ denote the open unit ball centered at the origin. We write
\begin{align*}
    \Omega:=\mathbb R^3\setminus B_1=\{x\in\mathbb R^3:|x|\geqslant 1\},
    \qquad
    \Omega^\circ:=\mathbb R^3\setminus \overline{B_1}=\{x\in\mathbb R^3:|x|>1\}.
\end{align*}
Sobolev spaces and weak derivatives on exterior domains are understood on the corresponding open interiors, while boundary values on particle surfaces are imposed in the trace sense. The boundary has zero Lebesgue measure, so this convention does not affect the energy integrals.
We identify Sobolev maps which agree almost everywhere in the open exterior. Pointwise estimates for solutions refer to their smooth interior representatives, and derivatives at a particle surface are taken from the exterior. The $L^\infty$ norm is understood as an essential supremum.

The order parameter takes values in
\begin{align*}
    \Szero:=\{Q\in\mathbb R^{3\times3}:Q=Q^\top,\ \tr Q=0\},
\end{align*}
with Frobenius inner product $\ip{A}{B}=\tr(AB)$. The normalized Landau--de Gennes energy is
\begin{align*}
    \mathcal E[Q;\Omega]
    :=\int_\Omega \left[\frac{\varepsilon^2}{2}|\nabla Q|^2+f_B(Q)\right]\diff x,
\end{align*}
where $\varepsilon^2=L/R_{\rm p}^2$, with $L>0$ and $R_{\rm p}$ the particle radius before rescaling. Unless otherwise stated, $\varepsilon>0$ is fixed. The bulk potential is
\begin{align*}
    f_B(Q)=\frac a2\tr(Q^2)-\frac b3\tr(Q^3)+\frac c4\tr(Q^2)^2+d_B,
    \qquad a<0,\quad b,c>0,
\end{align*}
where $d_B=s_*^3(3cs_*-b)/27$ is chosen so that $\min f_B=0$. Its vacuum manifold is
\begin{align*}
    \Ustar=\left\{s_*\left(n\otimes n-\frac13I\right):n\in\mathbb S^2\right\},
    \qquad
    s_*:=\frac{b+\sqrt{b^2-24ac}}{4c}.
\end{align*}
The bulk gradient is
\begin{align}\label{eq:bulk-gradient}
    \nabla f_B(Q)=aQ-b\left(Q^2-\frac13\abs Q^2\Id\right)+c\abs Q^2Q,
\end{align}
and $s_*$ satisfies
\begin{align}\label{eq:sstar-relation}
    2cs_*^2-bs_*+3a=0.
\end{align}

We impose strong homeotropic anchoring on the colloid surface. With $e_r=x/|x|$,
\begin{align*}
    Q_\Omega(x)=s_*\left(e_r(x)\otimes e_r(x)-\frac13I\right)
    \qquad\text{on }\partial B_1.
\end{align*}
The far-field state is
\begin{align*}
    Q_\infty:=s_*\left(e_z\otimes e_z-\frac13I\right),
    \qquad e_z=(0,0,1)^\top.
\end{align*}
Throughout the paper we use the Beppo--Levi space
\begin{align*}
    D^{1,2}(\Omega;\Szero)
    :=\{v\in L^6(\Omega^\circ;\Szero):\nabla v\in L^2(\Omega^\circ;(\Szero)^3)\},
\end{align*}
with no zero trace condition imposed on the inner boundary. The far-field condition is
\begin{align*}
    Q-Q_\infty\in D^{1,2}(\Omega;\Szero).
\end{align*}

For later use, the trace condition $Q=Q_\Omega$ on $\partial B_1$ is equivalent to requiring that the extension $\widetilde Q$ obtained by setting
\begin{align*}
    \widetilde Q(x)=s_*\left(x\otimes x-\tfrac13|x|^2I\right)
    \qquad\text{in }B_1
\end{align*}
satisfy $\widetilde Q-Q_\infty\in D^{1,2}(\R^3;\Szero)$. Indeed, both pieces are in $H^1$ on bounded truncations, and integration by parts shows that the surface term in the distributional gradient vanishes precisely when their traces agree. The same observation applies to the translated balls below. Only the exterior energy is minimized.

Critical points satisfy
\begin{align}\label{eq:LdG}
    -\varepsilon^2\Delta Q+\nabla f_B(Q)=0
    \qquad\text{in }\Omega^\circ.
\end{align}

\begin{definition}[Symmetry group action]\label{definition of symmetry ansatz}
For $T\in O(3)$ and $Q$ defined on $D$, define on $TD$
\begin{align*}
    (T\star Q)(x):=TQ(T^{-1}x)T^\top.
\end{align*}
\end{definition}
The single-colloid Saturn-ring class imposes axial symmetry around the $z$-axis and reflection symmetry across the plane $z=0$. If $R_\theta$ is the rotation of angle $\theta$ around the $z$-axis and $S_z=\operatorname{diag}(1,1,-1)$, set
\begin{align*}
\begin{aligned}
\mathcal{A}_{\Omega}^{\mathrm{SR}}
:=\Big\{Q\in H^1_{\mathrm{loc}}(\Omega^\circ;\Szero):\;&
\mathcal E[Q;\Omega]<\infty,
\quad Q=Q_\Omega\text{ on }\partial B_1,\\
&Q-Q_\infty\in D^{1,2}(\Omega;\Szero),\\
&S_z\star Q=Q,
\quad R_\theta\star Q=Q\text{ for all }\theta\in[0,2\pi)\Big\}.
\end{aligned}
\end{align*}
Here and below, each symmetry identity holds almost everywhere for each fixed transformation. By continuity it then holds pointwise for the interior representative of a solution.

\subsection{Main Results}
Our three main results are as follows. First, we prove the tensorial $O(|x|^{-1})$ decay suggested in \cite[Remark~6]{AlamaBronsardLamy2016}. Second, in the Saturn-ring symmetry class we improve this to the quadrupolar rate $O(|x|^{-3})$. Third, we prove variational decoupling for a fixed number of equally spaced unit balls on a line as their separation tends to infinity.

\begin{theorem}[Far-field decay]\label{Far-field Decay}
Let $Q$ minimize the Landau--de Gennes energy among all finite-energy maps in $H_{\mathrm{loc}}^1(\Omega^\circ;\Szero)$ satisfying $Q=Q_\Omega$ on $\partial B_1$ and $Q-Q_\infty\in D^{1,2}(\Omega;\Szero)$. Then there exist $C>0$ and $R>1$ such that
\begin{align*}
    |Q(x)-Q_\infty|\leqslant \frac{C}{|x|}
    \qquad (|x|\geqslant R).
\end{align*}
\end{theorem}

\begin{theorem}[Quadrupole decay]\label{Quadrupole Decay}
Let $Q_0$ minimize the Landau--de Gennes energy over $\mathcal{A}_{\Omega}^{\mathrm{SR}}$. Then there exist $C>0$ and $R>1$ such that
\begin{align*}
    |Q_0(x)-Q_\infty|\leqslant \frac{C}{|x|^3}
    \qquad (|x|\geqslant R).
\end{align*}
\end{theorem}

We note that $Q_0$ satisfies \eqref{eq:LdG} against arbitrary test fields. Indeed, for $H\in C_c^\infty(\Omega^\circ;\Szero)$, set
\begin{align*}
    H_{\rm sym}=\frac1{4\pi}\int_0^{2\pi}
    \left(R_\theta\star H+S_z\star(R_\theta\star H)\right)\diff\theta.
\end{align*}
All the fields in the integral are supported in a common compact annulus in $\Omega^\circ$. Thus $H_{\rm sym}$ is a smooth compactly supported test field with both symmetries. By invariance of the energy and of $Q_0$, the first variation at $Q_0$ in the direction $H$ equals that in the direction $H_{\rm sym}$, which vanishes by minimality in $\mathcal A_\Omega^{\rm SR}$.

The only one-colloid far-field bound needed for the following decoupling theorem is that of Theorem~\ref{Far-field Decay}. The sharper estimate in Theorem~\ref{Quadrupole Decay} can be used to refine tail estimates under additional symmetry assumptions, but it is not part of the compactness argument.

\begin{theorem}[Variational decoupling for finitely many distant colloids]\label{thm:main-n-colloid-decoupling}
Let $n\geqslant2$ be fixed. For $d>4$, set
\begin{align*}
    p_i^d=\left(i-\frac{n+1}{2}\right)d e_x,
    \qquad i=1,\ldots,n,
\end{align*}
and
\begin{align*}
    \Omega_{n,d}:=\mathbb R^3\setminus\bigcup_{i=1}^n B_1(p_i^d),
    \qquad
    \Omega:=\mathbb R^3\setminus B_1(0).
\end{align*}
Let $\mathcal{A}_{\Omega}$ and $\mathcal{A}_{\Omega_{n,d}}$ be the one-colloid and $n$-colloid unrestricted admissible classes defined in Section~\ref{sec:n-colloid-variational-decoupling}, and define
\begin{align*}
    m_1:=\inf_{Q\in\mathcal{A}_{\Omega}}\mathcal E_\Omega(Q),
    \qquad
    \mathcal M_1:=\{Q\in\mathcal{A}_{\Omega}:\mathcal E_\Omega(Q)=m_1\},
\end{align*}
\begin{align*}
    m_{n,d}:=\inf_{Q\in\mathcal{A}_{\Omega_{n,d}}}\mathcal E_{\Omega_{n,d}}(Q).
\end{align*}
Fix a cut-off $\eta$ as in the construction of \eqref{eq:exact-n-superposition}, independently of $d$. For each $d>4$, let $Q_d$ be any minimizer of $\mathcal E_{\Omega_{n,d}}$ over $\mathcal{A}_{\Omega_{n,d}}$. Then
\begin{align*}
    m_{n,d}\to n m_1
    \qquad\text{as }d\to\infty.
\end{align*}
Moreover, for every sequence $d_k\to\infty$, after passing to a common subsequence there exist $Q_1,\ldots,Q_n\in\mathcal M_1$ such that, for each $i=1,\ldots,n$,
\begin{align*}
    Q_{d_k}(p_i^{d_k}+\cdot)\to Q_i
    \qquad\text{in }C^m_{\mathrm{loc}}(\Omega^\circ;\Szero)
\end{align*}
for every integer $m\geqslant0$. The convergence is also smooth up to $\partial B_1$ on compact boundary charts. In addition,
\begin{align*}
    \left\|Q_{d_k}-U_{d_k}[Q_1,\ldots,Q_n]\right\|_{L^\infty(\Omega_{n,d_k})}\to0,
\end{align*}
where $U_d$ is the exact boundary-compatible cut-off superposition defined in \eqref{eq:exact-n-superposition}. Consequently, if
\begin{align*}
    \mathcal S_{n,d}:=\{U_d[P_1,\ldots,P_n]:P_i\in\mathcal M_1\},
\end{align*}
then
\begin{align*}
    \operatorname{dist}_{L^\infty}(Q_d,\mathcal S_{n,d})\to0
    \qquad\text{as }d\to\infty.
\end{align*}
If the one-colloid minimizer $Q_0$ is unique up to almost everywhere equality, then
\begin{align*}
    \left\|Q_d-U_d[Q_0,\ldots,Q_0]\right\|_{L^\infty(\Omega_{n,d})}\to0.
\end{align*}
\end{theorem}

\section{Initial Decay Estimates}

Unless otherwise stated, all constants and exterior radii below may depend on $a,b,c,\eps$ and on the solution $Q$. The constants may also depend on the chosen exterior radius, but never on $x$.

Throughout the decay arguments we fix $0<\eps<\infty$. We consider finite-energy weak solutions of \eqref{eq:LdG} in $\Omega^\circ$ with $Q-\Qinf\in D^{1,2}(\Omega;\Szero)$, testing against $C_c^\infty(\Omega^\circ;\Szero)$. No boundary condition is needed in this section. Since $\nabla f_B$ has cubic growth, $\Delta Q\in L^2_{\mathrm{loc}}(\Omega^\circ)$. Interior $W^{2,2}$ estimates, Sobolev embedding and elliptic bootstrapping give a smooth representative, which we use throughout. The scalar inequalities for $|z|$ are understood in the weak sense, including at the zeros of $z$.

The purpose of this section is to prove the decay rate suggested in Remark~6 of Alama--Bronsard--Lamy \cite{AlamaBronsardLamy2016}:
\begin{align*}
    \abs{Q(x)-\Qinf}\leqslant \frac C{\abs x}
    \qquad\text{for }\abs x\text{ sufficiently large}.
\end{align*}
The proof does not use axial or reflection symmetry. Its main point is to replace the fixed linear splitting into Goldstone and massive modes by local graph coordinates for the vacuum manifold near $\Qinf$. In these coordinates, the true massive error is not the fixed normal projection of $Q-\Qinf$, but the deviation from the local graph of $\Ustar$.

\subsection{Functional setting and known far-field estimates}

We first record the relation between the homogeneous Sobolev condition used here and the Hilbert space used in \cite{AlamaBronsardLamy2016}. Define
\begin{align*}
    D^{1,2}(\Omega)
    :=\{v\in L^6(\Omega^\circ):\nabla v\in L^2(\Omega^\circ)\},
\end{align*}
where no zero trace condition is imposed on $\partial B_1$. Alama--Bronsard--Lamy use
\begin{align*}
    H
    :=\left\{v\in H^1_{\mathrm{loc}}(\Omega^\circ):
    \int_\Omega \abs{\nabla v}^2 \diff x
    +\int_\Omega \frac{\abs v^2}{\abs x^2} \diff x<\infty
    \right\}.
\end{align*}
The same definitions are used componentwise for $\Szero$-valued maps.

\begin{proposition}[Equivalence of the two perturbation spaces]\label{prop:space-equivariance}
For the exterior domain $\Omega=\R^3\setminus B_1$,
\begin{align*}
    D^{1,2}(\Omega)=H
\end{align*}
as sets. More precisely, if $v\in H$, then
\begin{align*}
    \norm{v}_{L^6(\Omega)}
    \leqslant C\left(
    \norm{\nabla v}_{L^2(\Omega)}
    +\left\|\frac{v}{\abs x}\right\|_{L^2(\Omega)}
    \right),
\end{align*}
and, if $v\in D^{1,2}(\Omega)$, then
\begin{align*}
    \left\|\frac{v}{\abs x}\right\|_{L^2(\Omega)}
    \leqslant C\left(
    \norm{\nabla v}_{L^2(\Omega)}+\norm{v}_{L^6(\Omega)}
    \right).
\end{align*}
Consequently
\begin{align*}
    \Qinf+D^{1,2}(\Omega;\Szero)=\Qinf+H(\Omega;\Szero).
\end{align*}
\end{proposition}

\begin{proof}
First suppose that $v\in D^{1,2}(\Omega)$. Since $v\in L^6(\Omega)$, we have $v\in L^2_{\mathrm{loc}}(\Omega)$, hence $v\in H^1_{\mathrm{loc}}(\Omega^\circ)$. It remains to estimate the Hardy term. Choose $\chi\in C^\infty(\R^3)$ such that $\chi=0$ on $B_{3/2}$ and $\chi=1$ on $\R^3\setminus B_2$, and extend $\chi v$ by zero to all of $\R^3$. Then $\chi v\in D^{1,2}(\R^3)$, and the classical Hardy inequality in dimension three gives
\begin{align*}
    \int_{\abs x\geqslant 2}\frac{\abs v^2}{\abs x^2}\diff x
    &\leqslant\int_{\R^3}\frac{\abs{\chi v}^2}{\abs x^2}\diff x  \\
    &\leqslant 4\int_{\R^3}\abs{\nabla(\chi v)}^2\diff x  \\
    &\leqslant C\int_\Omega\abs{\nabla v}^2\diff x
       +C\int_{3/2<\abs x<2}\abs v^2\diff x.
\end{align*}
By H\"older's inequality, $\norm{v}_{L^2(1<\abs x<2)}\leqslant C\norm{v}_{L^6(\Omega)}$. This controls both the last annular term and the Hardy term on $1<\abs x<2$. Hence $v\in H$.

Conversely, assume $v\in H$. We prove $v\in L^6(\Omega)$. For the local part $\Omega\cap B_4$, we have 
\begin{align*}
\| v \|_{L^{2}(\Omega\cap B_{4})}^{2}\leqslant 16 \int_{\Omega \cap B_{4}}\frac{|v|^{2}}{|x|^{2}}\diff x<\infty.
\end{align*}
Therefore, $v\in H^{1}(\Omega \cap B_{4})$, and by Sobolev embedding $v\in L^{6}(\Omega\cap B_{4})$. For the exterior part, let
\begin{align*}
    A_k:=\{2^k<\abs x<2^{k+1}\},
    \qquad
    A_k^*:=\{2^{k-1}<\abs x<2^{k+2}\},
    \qquad k\geqslant2.
\end{align*}
The scaled Sobolev inequality on annuli gives
\begin{align*}
    \norm{v}_{L^6(A_k)}^2
    \leqslant C\left(
    \norm{\nabla v}_{L^2(A_k^*)}^2
    +2^{-2k}\norm{v}_{L^2(A_k^*)}^2
    \right).
\end{align*}
Indeed, after the change of variables $x=2^k y$, this is just the standard $W^{1,2}\hookrightarrow L^6$ inequality on the fixed annulus $\{1/2<\abs y<4\}$. Since $2^{-2k}\leqslant C\abs x^{-2}$ on $A_k^*$, we obtain
\begin{align*}
    \norm{v}_{L^6(A_k)}^6
    \leqslant C\left(
    \int_{A_k^*}\abs{\nabla v}^2
    +\int_{A_k^*}\frac{\abs v^2}{\abs x^2}
    \right)^3.
\end{align*}
Summing over $k$, using the bounded overlap of the enlarged annuli and the elementary inequality $\sum_k \alpha_k^3\leqslant (\sum_k\alpha_k)^3$ for $\alpha_k=\int_{A_k^*}(\abs{\nabla v}^2+\abs v^2/\abs x^2)\,\diff x$, yields
\begin{align*}
    \int_{\abs x>4}\abs v^6\,\diff x
    \leqslant C\left(
    \int_\Omega\abs{\nabla v}^2
    +\int_\Omega\frac{\abs v^2}{\abs x^2}
    \right)^3<\infty.
\end{align*}
Thus $v\in L^6(\Omega)$, and therefore $v\in D^{1,2}(\Omega)$. The estimates above also give the asserted norm comparison. The Hardy and Sobolev inequalities used here are standard; see, for instance, \cite[Chapters~2 and~8]{LiebLoss2001} and \cite[Sections~1.2.6 and~2.1.6]{Mazya2011}.
\end{proof}

For strong anchoring, the following estimates are due to Alama--Bronsard--Lamy \cite[Propositions~3 and~7]{AlamaBronsardLamy2016}. We give an interior argument for fixed $\eps$ which does not use the boundary condition.

\begin{proposition}[Known far-field estimates]\label{prop:ABL-estimates}
Let $Q\in \Qinf+H(\Omega;\Szero)$ be a finite-energy solution of \eqref{eq:LdG}. Then
\begin{align*}
    Q(x)\to \Qinf
    \qquad\text{as }\abs x\to\infty,
\end{align*}
and there exist constants $C_0=C_0(a,b,c,\eps)>0$ and $R_0=R_0(Q)>1$ such that
\begin{align}\label{eq:ABL-rate}
    \dist(Q(x),\Ustar)\leqslant \frac{C_0}{\abs x},
    \qquad
    \abs{\nabla Q(x)}\leqslant \frac{C_0}{\abs x}
    \qquad (\abs x\geqslant R_0).
\end{align}
\end{proposition}

Note that in \cite{AlamaBronsardLamy2016} the first constant in \eqref{eq:ABL-rate} is written with the factor $\sqrt L$. In the present non-dimensional notation $\eps>0$ is fixed, so this factor is absorbed into $C_0$.

\begin{proof}
Set $W=Q-\Qinf$ and $G=\nabla f_B$. In this proof $C$ depends only on $a,b,c,\eps$. As $\abs x\to\infty$, $\norm{W}_{L^6(B_2(x))}\to0$. Since $G(\Qinf)=0$ and $G$ is cubic, $\norm{\Delta W}_{L^2(B_2(x))}\to0$ as well. The interior $W^{2,2}$ estimate and Sobolev embedding give $W(x)\to0$.

For $A\in\Szero$ near $\Qinf$ we have, with $c_0>0$,
\begin{align*}
    \abs{G(A)}\geqslant c_0\dist(A,\Ustar),
    \qquad \ip{G(A)}{DG(A)G(A)}\geqslant c_0\abs{G(A)}^2.
\end{align*}
Indeed, if $V$ is a point of $\Ustar$ nearest to $A$, then $A-V$ is normal to $\Ustar$ at $V$. By the algebraic computation in Lemma~\ref{lem:hessian-spectrum} below and rotational invariance, $DG(V)$ annihilates the tangent space and is uniformly positive on the normal space. In particular, $DG(V)(A-V)$ is normal at $V$. Both inequalities follow from
$G(A)=DG(V)(A-V)+O(\abs{A-V}^2)$ and $DG(A)=DG(V)+O(\abs{A-V})$.

Put $v=\abs{G(Q)}^2$ and $h=\abs{\nabla Q}$. By the chain rule,
\begin{align*}
    \frac12\Delta v
    &\geqslant \eps^{-2}\ip{G(Q)}{DG(Q)G(Q)}-C\abs{G(Q)}h^2.
\end{align*}
Since $v\to0$, we have $v\leqslant1$ sufficiently far out. By Young's inequality, $(-\Delta+\lambda)v\leqslant Ch^4$ there for some $\lambda>0$. If $t>0$ and $h\leqslant2t$ on a ball $B_{1/t}(z)$ in this region, then $v(z)\leqslant Ct^4$. Indeed, $v(y)-t^4\abs{y-z}^4$ is nonpositive on the boundary and its image under $-\Delta+\lambda$ is bounded above by $Ct^4$, since $20s^2-\lambda s^4$ is bounded above for $s\geqslant0$. The claim then follows by the maximum principle.

For $\abs x$ sufficiently large, let $R=\abs x/2$ and maximize $(R-\abs{y-x})h(y)$ on $\overline{B_R(x)}$. If the maximum exceeds $8$, at a maximizing point $y$ we have $t:=h(y)>0$ and $h\leqslant2t$ on $B_{4/t}(y)\subset B_R(x)$. The preceding estimate gives $\abs{\Delta Q}\leqslant Ct^2$ on $B_{2/t}(y)$. The interior gradient estimate of Lemma~\ref{lem:gradient-estimate} below, with $\rho=\sigma/t$, gives
\begin{align*}
    t\leqslant Ct\left(\sigma^{-1}\sup_{B_R(x)}\abs W+\sigma\right),
    \qquad 0<\sigma\leqslant1.
\end{align*}
Choosing $\sigma$ small and then $\abs x$ large gives a contradiction since $\sup_{B_R(x)}\abs W\to0$. Hence $h(x)\leqslant 8/R$. Applying the ball estimate once more with $z=x$ and $t=32/\abs x$ gives $\dist(Q(x),\Ustar)\leqslant C\abs{G(Q(x))}\leqslant C\abs x^{-2}$ for all sufficiently large $\abs x$.
\end{proof}

\subsection{Local graph coordinates for the vacuum manifold}

Let
\begin{align*}
    T:=T_{\Qinf}\Ustar,
    \qquad
    N:=T^\perp\subset \Szero,
\end{align*}
and denote by $P_T$ and $P_N$ the corresponding orthogonal projections. The Hessian of $f_B$ at $\Qinf$ has kernel $T$. The key point is that $\Ustar$ is a smooth two-dimensional manifold, so near $\Qinf$ it can be represented as a graph over $T$, not merely approximated by $T$.

\begin{lemma}[Vacuum graph coordinates]\label{lem:vacuum-graph}
For $r,s>0$, define the cylindrical neighborhood of $\Qinf$ by
\begin{align*}
    \mathcal C_{r,s}(\Qinf)
    :=
    \left\{
        \Qinf+W\in \Szero:
        |P_TW|<r,\ |P_NW|<s
    \right\}.
\end{align*}
There exist $\rho,\eta>0$, an open ball $B_T(0,\rho)\subset T$, and a smooth map
\begin{align*}
    \Gamma:B_T(0,\rho)\to N
\end{align*}
such that
\begin{align}\label{eq:vacuum-graph}
    \Ustar\cap \mathcal C_{\rho,\eta}(\Qinf)
    =
    \left\{
        \Qinf+u+\Gamma(u):u\in B_T(0,\rho)
    \right\}.
\end{align}
Moreover
\begin{align*}
    \Gamma(0)=0,
    \qquad
    D\Gamma(0)=0,
\end{align*}
and, after reducing $\rho$ and $\eta$ if necessary,
\begin{align}\label{eq:Gamma-estimates}
    \abs{\Gamma(u)}\leqslant C\abs{u}^2,
    \quad
    \norm{D\Gamma(u)}\leqslant C\abs{u},
    \quad
    \norm{D^2\Gamma(u)}\leqslant C
    \quad (\abs{u}<\rho).
\end{align}
\end{lemma}

\begin{proof}
The manifold $\Ustar$ is the image of the smooth map
\begin{align*}
    n\in \mathbb S^2
    \longmapsto
    s_*\left(n\otimes n-\frac13\Id\right)\in \Szero.
\end{align*}
Near $e_3$, choose the representative with positive third component and write
\begin{align*}
    n(q)=\left(q_1,q_2,\sqrt{1-\abs{q}^2}\right),
    \qquad q=(q_1,q_2),
    \quad \abs{q}\ll1.
\end{align*}
In a sufficiently small neighborhood of $\Qinf$, every point of $\Ustar$
has a unique representative $n$ with $n_3>0$, and hence is covered uniquely by
this chart. Define
\begin{align*}
    \Phi(q):=
    s_*\left(n(q)\otimes n(q)-\frac13\Id\right)-\Qinf .
\end{align*}
Then $\Phi$ parametrizes $\Ustar-\Qinf$ near the origin. Its derivative at $q=0$ is
\begin{align*}
    D\Phi(0)[q]
    =
    s_*\big(q\otimes e_3+e_3\otimes q\big),
\end{align*}
where $q$ is identified with $(q_1,q_2,0)\in\R^3$. Hence $D\Phi(0)$ is an
isomorphism from $\R^2$ onto $T$.

Set
\begin{align*}
    \Psi(q):=P_T\Phi(q).
\end{align*}
Then $D\Psi(0):\R^2\to T$ is an isomorphism. By the inverse function theorem,
after shrinking the domain, $\Psi$ is a diffeomorphism from a neighborhood of
$0\in\R^2$ onto a neighborhood of $0\in T$. In particular, for some $\rho>0$,
the inverse
\begin{align*}
    q=q(u)
\end{align*}
is well-defined for $u\in B_T(0,\rho)$. Define
\begin{align*}
    \Gamma(u):=P_N\Phi(q(u)).
\end{align*}
Then
\begin{align*}
    \Phi(q(u))=u+\Gamma(u).
\end{align*}

Let $r_*>0$ be such that $\Ustar\cap B_{\Szero}(\Qinf,r_*)$ is covered by the
restriction of the above chart to the neighborhood on which $\Psi$ is one-to-one. We choose $\rho,\eta>0$ sufficiently small so that
\begin{align*}
    \sqrt{\rho^2+\eta^2}<r_*,
    \qquad
    \sup_{\abs{u}<\rho}\abs{\Gamma(u)}<\eta .
\end{align*}
Then every point of $\Ustar\cap \mathcal C_{\rho,\eta}(\Qinf)$ is covered by the
chart. If $Q\in \Ustar\cap \mathcal C_{\rho,\eta}(\Qinf)$, write
\begin{align*}
    Q-\Qinf=\Phi(q)
\end{align*}
for some $q$ in the above chart and set
\begin{align*}
    u:=P_T\Phi(q).
\end{align*}
Since $Q\in \mathcal C_{\rho,\eta}(\Qinf)$, we have $\abs{u}<\rho$. By the
definition of the inverse $q=q(u)$, it follows that
\begin{align*}
    Q-\Qinf
    =
    \Phi(q(u))
    =
    u+\Gamma(u).
\end{align*}
This proves
\begin{align*}
    \Ustar\cap \mathcal C_{\rho,\eta}(\Qinf)
    \subset
    \left\{
        \Qinf+u+\Gamma(u):u\in B_T(0,\rho)
    \right\}.
\end{align*}
The reverse inclusion follows from
\begin{align*}
    P_T(u+\Gamma(u))=u,
    \qquad
    P_N(u+\Gamma(u))=\Gamma(u),
\end{align*}
and from $\sup_{\abs{u}<\rho}\abs{\Gamma(u)}<\eta$. Therefore
\begin{align*}
    \Ustar\cap \mathcal C_{\rho,\eta}(\Qinf)
    =
    \left\{
        \Qinf+u+\Gamma(u):u\in B_T(0,\rho)
    \right\},
\end{align*}
which proves \eqref{eq:vacuum-graph}.

Since $q(0)=0$ and $\Phi(0)=0$, we have
\begin{align*}
    \Gamma(0)=0.
\end{align*}
Moreover,
\begin{align*}
    D\Gamma(0)
    =
    P_ND\Phi(0)Dq(0)
    =
    0,
\end{align*}
because $\operatorname{Range}D\Phi(0)=T$. The estimates
\eqref{eq:Gamma-estimates} follow from Taylor's theorem and the boundedness of
$D^2\Gamma$ on a sufficiently small ball:
\begin{align*}
    \Gamma(u)
    =
    \int_0^1(1-t)D^2\Gamma(tu)[u,u]\,\diff t,
\end{align*}
and
\begin{align*}
    D\Gamma(u)
    =
    \int_0^1D^2\Gamma(tu)[u,\cdot]\,\diff t.
\end{align*}
\end{proof}

Fix a solution as in Proposition~\ref{prop:ABL-estimates}. Choose $0<\delta_0<\rho$ so small that
\begin{align*}
    \delta_0+C\delta_0^2<\eta,
\end{align*}
where $C$ is the constant in \eqref{eq:Gamma-estimates}. Because
$Q(x)\to\Qinf$, after increasing $R_0$ we may assume
\begin{align*}
    \abs{Q(x)-\Qinf}<\delta_0
    \qquad
    (\abs{x}\geqslant R_0).
\end{align*}
Define $u$ on $\Omega^\circ$ and $z$ for $\abs x\geqslant R_0$ by
\begin{align*}
    u(x):=P_T(Q(x)-\Qinf),
    \qquad
    z(x):=P_N(Q(x)-\Qinf)-\Gamma(u(x)).
\end{align*}
For $\abs x\geqslant R_0$ we have $u(x)\in T$, $z(x)\in N$, and
\begin{align*}
    \abs{u(x)}
    \leqslant
    \abs{Q(x)-\Qinf}
    <
    \delta_0
    <
    \rho.
\end{align*}
Moreover, by \eqref{eq:Gamma-estimates},
\begin{align*}
    \abs{z(x)}
    \leqslant
    \abs{P_N(Q(x)-\Qinf)}+\abs{\Gamma(u(x))}
    \leqslant
    \delta_0+C\delta_0^2
    <
    \eta .
\end{align*}
Thus, for $\abs{x}\geqslant R_0$,
\begin{align*}
    Q(x)-\Qinf
    =
    u(x)+\Gamma(u(x))+z(x),
    \qquad
    u(x)\in T,
    \quad
    z(x)\in N.
\end{align*}
Here $z$ is the vertical error from the local graph of $\Ustar$. This is the true
massive error.

\begin{lemma}[Comparison between $z$ and the distance to $\Ustar$]\label{lem:z-dist}
By shrinking the cylindrical neighborhood in Lemma~\ref{lem:vacuum-graph}
if necessary, we can find $C\geqslant1$ such that for every
\begin{align*}
    U=u+\Gamma(u)+z,
    \qquad
    u\in B_T(0,\rho),
    \qquad
    z\in N,
    \qquad
    \abs z<\eta,
\end{align*}
one has
\begin{align}\label{eq:z-dist-comparable}
    C^{-1}\abs z
    \leqslant
    \dist(\Qinf+U,\Ustar)
    \leqslant
    \abs z.
\end{align}
Consequently, by Proposition~\ref{prop:ABL-estimates},
\begin{align}\label{eq:initial-z-grad-u}
    \abs{z(x)}\leqslant \frac C{\abs x},
    \qquad
    \abs{\nabla u(x)}\leqslant \abs{\nabla Q(x)}\leqslant \frac C{\abs x}
    \qquad (\abs x\geqslant R_0).
\end{align}
\end{lemma}

\begin{proof}
The upper bound follows by comparing $\Qinf+u+\Gamma(u)+z$ with the graph
point $\Qinf+u+\Gamma(u)\in\Ustar$. Indeed,
\begin{align*}
    \dist(\Qinf+u+\Gamma(u)+z,\Ustar)
    \leqslant
    \abs{(\Qinf+u+\Gamma(u)+z)-(\Qinf+u+\Gamma(u))}
    =
    \abs z.
\end{align*}

We prove the lower bound. Denote the original radii in Lemma~\ref{lem:vacuum-graph} by $\rho_0,\eta_0$. By \eqref{eq:Gamma-estimates} we may take $\rho=\eta>0$ so small that $3\rho<\min\{\rho_0,\eta_0\}$, $\sup_{\abs u<\rho}\abs{\Gamma(u)}<\rho$ and
\begin{align*}
    \sup_{B_T(0,2\rho)}\norm{D\Gamma}\leqslant 1.
\end{align*}
Set
\begin{align*}
    X:=\Qinf+u+\Gamma(u)+z,
    \qquad
    d:=\dist(X,\Ustar).
\end{align*}
Since $\Ustar$ is compact, there exists $Y\in\Ustar$ such that
\begin{align*}
    d=\abs{X-Y}.
\end{align*}
By the upper bound already proved,
\begin{align*}
    d\leqslant \abs z<\eta.
\end{align*}
It follows that
\begin{align*}
    \abs{P_T(Y-\Qinf)}&\leqslant\abs u+d<2\rho,\\
    \abs{P_N(Y-\Qinf)}&\leqslant\abs{\Gamma(u)}+\abs z+d<3\rho.
\end{align*}
Hence $Y\in\mathcal C_{\rho_0,\eta_0}(\Qinf)$, and there exists $v\in B_T(0,2\rho)$ such that
\begin{align*}
    Y=\Qinf+v+\Gamma(v).
\end{align*}
Thus
\begin{align*}
    d
    =
    \abs{X-Y}
    =
    \abs{(u-v)+(\Gamma(u)+z-\Gamma(v))}.
\end{align*}
Taking the $T$-projection gives
\begin{align*}
    \abs{u-v}\leqslant d.
\end{align*}
Taking the $N$-projection gives
\begin{align*}
    \abs{\Gamma(u)+z-\Gamma(v)}\leqslant d.
\end{align*}
Therefore
\begin{align*}
\begin{aligned}
    \abs z
    &\leqslant
    \abs{\Gamma(u)+z-\Gamma(v)}
    +
    \abs{\Gamma(v)-\Gamma(u)}
    \\
    &\leqslant
    d+\sup_{B_T(0,2\rho)}\norm{D\Gamma}\,\abs{u-v}
    \\
    &\leqslant
    d+d
    =
    2d.
\end{aligned}
\end{align*}
Hence
\begin{align*}
    \frac12\abs z
    \leqslant
    \dist(\Qinf+U,\Ustar),
\end{align*}
which proves the lower bound in \eqref{eq:z-dist-comparable}.

Finally, decreasing $\delta_0$ and increasing $R_0$ if necessary, we apply \eqref{eq:z-dist-comparable} to
\begin{align*}
    Q(x)-\Qinf=u(x)+\Gamma(u(x))+z(x)
\end{align*}
and use \eqref{eq:ABL-rate} to obtain
\begin{align*}
    \abs{z(x)}
    \leqslant
    C\,\dist(Q(x),\Ustar)
    \leqslant
    \frac C{\abs x}.
\end{align*}
Moreover,
\begin{align*}
    u=P_T(Q-\Qinf),
\end{align*}
and $P_T$ is an orthogonal projection. Hence
\begin{align*}
    \nabla u=P_T\nabla Q,
    \qquad
    \abs{\nabla u}\leqslant \abs{\nabla Q}.
\end{align*}
Using \eqref{eq:ABL-rate} again gives
\begin{align*}
    \abs{\nabla u(x)}
    \leqslant
    \abs{\nabla Q(x)}
    \leqslant
    \frac C{\abs x}.
\end{align*}
This proves \eqref{eq:initial-z-grad-u}.
\end{proof}

\subsection{Projected equations and algebraic cancellations}

In this section we consider the projection of $U:=Q-\Qinf$. Set
\begin{align*}
    F(U):=\nabla f_B(\Qinf+U),
    \qquad U\in \Szero.
\end{align*}
Then the equation for $U$ is
\begin{align}\label{eq:U-equation}
    -\eps^2\Delta U+F(U)=0.
\end{align}
For $u\in T$ small, define
\begin{align*}
    g(u):=u+\Gamma(u),
    \qquad
    A(u):=DF(g(u)).
\end{align*}
Since $\Qinf+g(u)\in\Ustar$, we have
\begin{align}\label{eq:F-on-vacuum-zero}
    F(g(u))=0.
\end{align}
Identifying the Hessian on $\Szero$ with the corresponding self-adjoint operator for the Frobenius inner product, we have
\begin{align*}
    A(0)=DF(0)=D^2f_B(\Qinf)=:H_\infty.
\end{align*}

\begin{lemma}[Hessian at $\Qinf$]\label{lem:hessian-spectrum}
The tangent space $T$ is the kernel of $H_\infty$. On $N=T^\perp$, $H_\infty$ is positive definite. More precisely,
\begin{align*}
    M:=P_NH_\infty|_N:N\to N
\end{align*}
satisfies
\begin{align*}
    \ip{M\xi}{\xi}\geqslant \mu\abs\xi^2
    \qquad\text{for all }\xi\in N,
\end{align*}
where one may take
\begin{align}\label{eq:mu-definition}
    \mu=\min\left\{bs_*,-a+\frac23cs_*^2\right\}>0.
\end{align}
\end{lemma}

\begin{proof}
A direct differentiation of \eqref{eq:bulk-gradient} gives
\begin{align}\label{eq:Hessian-formula}
    H_\infty[V]
    =aV-b\left(\Qinf V+V\Qinf-\frac23\ip{\Qinf}{V}\Id\right)
    +c\left(\abs{\Qinf}^2V+2\ip{\Qinf}{V}\Qinf\right).
\end{align}
The tangent space is spanned by
\begin{align*}
    e_1\otimes e_3+e_3\otimes e_1,
    \qquad
    e_2\otimes e_3+e_3\otimes e_2,
\end{align*}
and a direct substitution in \eqref{eq:Hessian-formula}, using \eqref{eq:sstar-relation}, gives $H_\infty=0$ on this space. The normal space decomposes into the scalar direction $\R\Qinf$ and the biaxial plane
\begin{align*}
    \left\{
    \begin{pmatrix}
    q_1&q_2&0\\ q_2&-q_1&0\\ 0&0&0
    \end{pmatrix}:q_1,q_2\in\R
    \right\}.
\end{align*}
On the biaxial plane the eigenvalue is $bs_*$. On the scalar direction the eigenvalue is
\begin{align*}
    m_s
    =a-\frac23bs_*+2cs_*^2
    =-a+\frac23cs_*^2
    =-2a+\frac13bs_*.
\end{align*}
Here we used $2cs_*^2=bs_*-3a$. Since $a<0$ and $b,c,s_*>0$, both $bs_*$ and $m_s$ are positive. The orthogonal decomposition above gives \eqref{eq:mu-definition} and $\ker H_\infty=T$.
\end{proof}

The next lemma gives the algebraic cancellation that removes the apparent obstruction in the fixed Goldstone/massive decomposition.

\begin{lemma}[Algebraic estimates in graph coordinates]\label{lem:algebraic-estimates}
Fix $0<r_1<\min\{\rho,\eta\}$. There exists $C>0$ such that for all $u\in T$ and $z\in N$ with $\abs u,\abs z\leqslant r_1$,
\begin{align}
    \abs{P_TF(g(u)+z)}
    &\leqslant C\left(\abs u\abs z+\abs z^2\right),
    \label{eq:PTF-estimate}\\
    \abs{P_NF(g(u)+z)-Mz}
    &\leqslant C\left(\abs u\abs z+\abs z^2\right).
    \label{eq:PNF-estimate}
\end{align}
\end{lemma}

\begin{proof}
Taylor expansion of $F$ at $g(u)$, where $\Qinf+g(u)\in\Ustar$, gives
\begin{align}\label{eq:Taylor-F}
    F(g(u)+z)=F(g(u))+A(u)z+R(u,z),
    \qquad
    \abs{R(u,z)}\leqslant C\abs z^2.
\end{align}
The remainder estimate is uniform since $D^2F$ is bounded on the compact set of points $g(u)+tz$ with $\abs u,\abs z\leqslant r_1$ and $0\leqslant t\leqslant1$. By \eqref{eq:F-on-vacuum-zero}, $F(g(u))=0$. Since $F$ is polynomial, $A(u)$ is smooth and
\begin{align}\label{eq:AminusA0}
    \norm{A(u)-A(0)}\leqslant C\abs u.
\end{align}
Also $A(0)=H_\infty$, $P_TH_\infty z=0$ for $z\in N$, and $P_NH_\infty z=Mz$. Therefore
\begin{align*}
    P_TA(u)z=P_T(A(u)-A(0))z,
\end{align*}
and
\begin{align*}
    P_NA(u)z-Mz=P_N(A(u)-A(0))z.
\end{align*}
Combining these two identities with \eqref{eq:Taylor-F} and \eqref{eq:AminusA0} gives \eqref{eq:PTF-estimate} and \eqref{eq:PNF-estimate}.
\end{proof}

We now derive the projected PDE system. Since $T$ and $N$ are fixed linear subspaces of $\Szero$, if $\Gamma(u)$ and $z$ take values in $N$ in a neighborhood of $x$, then $\Delta\Gamma(u(x))\in N$ and $\Delta z(x)\in N$. Hence their $T$-projections vanish.

\begin{lemma}[Chain rule for $\Delta\Gamma(u)$]\label{lem:chain-rule-Gamma}
Let $D\subset\R^3$ be open and $u\in C^2(D;T)$ with $u(D)\subset B_T(0,\rho)$. Write $u=(u^1,u^2)$ in an orthonormal basis of $T$. Then
\begin{align}\label{eq:Delta-Gamma}
    \Delta\Gamma(u)
    =D\Gamma(u)[\Delta u]
    +\sum_{j=1}^3D^2\Gamma(u)[\partial_j u,\partial_j u].
\end{align}
Consequently,
\begin{align}\label{eq:Delta-Gamma-bound}
    \abs{\Delta\Gamma(u)}
    \leqslant C\abs u\abs{\Delta u}+C\abs{\nabla u}^2.
\end{align}
\end{lemma}

\begin{proof}
For each coordinate component $\Gamma^\alpha$ of $\Gamma$ in an orthonormal basis of $N$, the ordinary chain rule gives
\begin{align*}
    \partial_j(\Gamma^\alpha(u))
    =\sum_{\ell=1}^2\partial_\ell\Gamma^\alpha(u)\,\partial_j u^\ell.
\end{align*}
Differentiating once more,
\begin{align*}
    \partial_{jj}(\Gamma^\alpha(u))
    =\sum_{\ell=1}^2\partial_\ell\Gamma^\alpha(u)\,\partial_{jj}u^\ell
    +\sum_{\ell,m=1}^2\partial_{\ell m}\Gamma^\alpha(u)\,\partial_j u^\ell\partial_j u^m.
\end{align*}
Summing over $j=1,2,3$ gives \eqref{eq:Delta-Gamma}. The bound \eqref{eq:Delta-Gamma-bound} follows from \eqref{eq:Gamma-estimates}.
\end{proof}

\begin{proposition}[Projected equations]\label{prop:projected-equations}
For $\abs x\geqslant R_0$ with $R_0$ sufficiently large, the graph-coordinate fields $u$ and $z$ satisfy
\begin{align}\label{eq:tangent-equation-exact}
    -\eps^2\Delta u+P_TF(g(u)+z)=0,
\end{align}
and
\begin{align}\label{eq:normal-equation-exact}
    -\eps^2\Delta z+Mz
    =\eps^2\Delta\Gamma(u)-\big(P_NF(g(u)+z)-Mz\big).
\end{align}
In particular, for $R_0$ sufficiently large,
\begin{align}
    \abs{\Delta u}
    &\leqslant C\left(\abs u\abs z+\abs z^2\right),
    \label{eq:tangent-ineq}\\
    \abs{-\eps^2\Delta z+Mz}
    &\leqslant C\left(\abs{\nabla u}^2+\abs u\abs z+\abs z^2\right).
    \label{eq:normal-ineq}
\end{align}
\end{proposition}

\begin{proof}
Insert $U=u+\Gamma(u)+z$ into \eqref{eq:U-equation}. The $T$-projection gives \eqref{eq:tangent-equation-exact}, because $P_T\Delta\Gamma(u)=P_T\Delta z=0$. The $N$-projection gives
\begin{align*}
    -\eps^2\Delta(\Gamma(u)+z)+P_NF(g(u)+z)=0.
\end{align*}
Adding and subtracting $Mz$ yields \eqref{eq:normal-equation-exact}. Take $R_0$ sufficiently large that $\abs u,\abs z\leqslant r_1$ in this region. Since $\varepsilon$ is fixed, estimate \eqref{eq:tangent-ineq} follows directly from \eqref{eq:tangent-equation-exact} and \eqref{eq:PTF-estimate} by absorbing $\varepsilon$ into the constant.

For the normal equation, we also absorb $\varepsilon$ into the constant, then use \eqref{eq:PNF-estimate} and \eqref{eq:Delta-Gamma-bound}:
\begin{align*}
    \abs{-\eps^2\Delta z+Mz}
    \leqslant C\abs u\abs{\Delta u}+C\abs{\nabla u}^2
       +C\abs u\abs z+C\abs z^2.
\end{align*}
Substituting \eqref{eq:tangent-ineq} into the first term gives
\begin{align*}
    \abs u\abs{\Delta u}
    \leqslant C\abs u^2\abs z+C\abs u\abs z^2.
\end{align*}
Since $u(x)\to 0$ and $z(x)\to 0$ as $|x|\to \infty$, we can increase $R_0$ so that these two terms are bounded by $C(\abs u\abs z+\abs z^2)$. This proves \eqref{eq:normal-ineq}.
\end{proof}

\subsection{Kato inequality, absorption, and exterior comparison}

The normal equation is massive. The following lemma converts \eqref{eq:normal-ineq} into a scalar inequality for $\abs z$.

\begin{lemma}[Kato inequality and absorption]\label{lem:kato-absorption}
After increasing $R_0$ if necessary, $w:=\abs z$ belongs to $C(\Omega_{R_0})\cap H^1_{\mathrm{loc}}(\Omega_{R_0})$, tends to zero at infinity and satisfies the following inequality in the weak sense on $\Omega_{R_0}:=\{\abs x>R_0\}$:
\begin{align}\label{eq:N-prime}
    \left(-\eps^2\Delta+\frac\mu2\right)w
    \leqslant C\abs{\nabla u}^2,
\end{align}
where $\mu>0$ is given by \eqref{eq:mu-definition}.
\end{lemma}

\begin{proof}
Let
\begin{align*}
    G:=-\eps^2\Delta z+Mz.
\end{align*}
By \eqref{eq:normal-ineq},
\begin{align}\label{eq:G-bound}
    \abs G\leqslant C\left(\abs{\nabla u}^2+\abs u\abs z+\abs z^2\right).
\end{align}
Set $z/\abs z=0$ at the zeros of $z$. Kato's inequality gives, in the distributional sense,
\begin{align*}
    \Delta\abs z\geqslant \frac z{\abs z}\cdot \Delta z
    \qquad\text{in }\Omega_{R_0}.
\end{align*}
Indeed, for $\delta>0$ the convexity of the regularized norm gives $\Delta(\abs z^2+\delta^2)^{1/2}\geqslant z\cdot\Delta z/(\abs z^2+\delta^2)^{1/2}$. Testing against nonnegative smooth functions of compact support and passing to the limit by dominated convergence gives the assertion on the whole region (cf.~\cite{Kato1972}). Also, $\abs z$ is locally Lipschitz since $z$ is smooth. Therefore
\begin{align*}
    -\eps^2\Delta\abs z
    +\frac z{\abs z}\cdot Mz
    \leqslant \frac z{\abs z}\cdot G
    \leqslant \abs G.
\end{align*}
Since $M$ is positive definite on $N$,
\begin{align*}
    \frac z{\abs z}\cdot Mz\geqslant \mu\abs z.
\end{align*}
Combining this with \eqref{eq:G-bound}, we obtain
\begin{align*}
    \left(-\eps^2\Delta+\mu\right)\abs z
    \leqslant C\abs{\nabla u}^2+C(\abs u+\abs z)\abs z.
\end{align*}
Because $u(x)\to0$ and $z(x)\to0$, choose $R_0$ so large that
\begin{align*}
    C(\abs u+\abs z)\leqslant \frac\mu2
    \qquad\text{on }\Omega_{R_0}.
\end{align*}
Absorbing this term into the left-hand side gives \eqref{eq:N-prime}.
\end{proof}

We shall repeatedly use the following elementary comparison lemma for exterior massive equations. The maximum principle and comparison principle used below are standard; see \cite[Chapter~3]{GilbargTrudinger2001}.

\begin{lemma}[Exterior comparison with algebraic barriers]
\label{lem:exterior-comparison}
Let $R\geqslant0$, $A\in\R$, $p>0$, $\lambda>0$, and let $w\geqslant0$ satisfy $w\in C(\Omega_R)\cap H^1_{\mathrm{loc}}(\Omega_R)$, where $\Omega_R:=\{x\in\R^3:|x|>R\}$. Assume that $w(x)\to0$ as $|x|\to\infty$ and that
\begin{align*}
    (-\eps^2\Delta+\lambda)w\leqslant A|x|^{-p}
\end{align*}
in the weak sense in $\Omega_R$. Then there exist $R_1>R$ and $C>0$ such that
\begin{align*}
    w(x)\leqslant C|x|^{-p}\qquad (|x|\geqslant R_1).
\end{align*}
\end{lemma}

\begin{proof}
Choose $R_1>R$ so large that
\begin{align*}
    \eps^2 p|p-1| |x|^{-2}\leqslant \frac{\lambda}{2}\qquad (|x|\geqslant R_1).
\end{align*}
For $\phi(x)=K|x|^{-p}$, using $\Delta |x|^{-p}=p(p-1)|x|^{-p-2}$ in $\R^3\setminus\{0\}$, we obtain
\begin{align*}
    (-\eps^2\Delta+\lambda)\phi
    &=K\left(\lambda |x|^{-p}-\eps^2p(p-1)|x|^{-p-2}\right)\\
    &\geqslant \frac{\lambda K}{2}|x|^{-p}
\end{align*}
for $\abs x\geqslant R_1$. Choose $K>0$ so large that $\lambda K/2\geqslant A$ and $w\leqslant \phi$ on $\partial B_{R_1}$. For any $\delta>0$, $w-\phi-\delta$ is a weak subsolution of the homogeneous inequality on $R_1<\abs x<S$ and is nonpositive on both boundary spheres for all sufficiently large $S$. The weak maximum principle, followed by $S\to\infty$ and $\delta\downarrow0$, gives the claim.
\end{proof}

\begin{proposition}[First improvement of the normal error]\label{prop:z-rminus2}
There exists $C>0$ such that
\begin{align}\label{eq:z-rminus2}
    \abs{z(x)}\leqslant \frac C{\abs x^2}
    \qquad (\abs x\geqslant R_1)
\end{align}
for some sufficiently large $R_1$.
\end{proposition}

\begin{proof}
From \eqref{eq:initial-z-grad-u}, $\abs{\nabla u}\leqslant C\abs x^{-1}$. Hence \eqref{eq:N-prime} gives
\begin{align*}
    \left(-\eps^2\Delta+\frac\mu2\right)\abs z
    \leqslant C\abs x^{-2}.
\end{align*}
Since $z(x)\to0$, Lemma~\ref{lem:exterior-comparison} with $p=2$ yields \eqref{eq:z-rminus2}.
\end{proof}

\subsection{Initial tangent decay and gradient improvement}

Using \eqref{eq:z-rminus2} in \eqref{eq:tangent-ineq} and increasing $R_1$ if necessary gives
\begin{align}\label{eq:tangent-after-z2}
    \abs{\Delta u}
    \leqslant C\left(\abs x^{-2}\abs u+\abs x^{-4}\right)
    \qquad (\abs x\geqslant R_1).
\end{align}
This is the point where large-ball local elliptic estimates become scale-consistent: after rescaling a ball of radius comparable to $\abs{x_0}$, the coefficient $\abs x^{-2}$ becomes a bounded zeroth-order coefficient.

We use the following standard local estimate, which follows from the interior $W^{2,2}$ estimate and Sobolev embedding (see \cite[Chapter~9]{GilbargTrudinger2001} and \cite[Chapter~6]{Evans2010}).

\begin{lemma}[Local elliptic estimate in rescaled balls]\label{lem:local-L6-Linfty}
Let $v\in L^{6}(B_{2})$ be a distributional solution of $\Delta v=H$ in $B_2\subset\R^3$, where $H\in L^{6}(B_{2})$. Then
\begin{align*}
    \norm{v}_{L^\infty(B_1)}
    \leqslant C\left(
    \norm{v}_{L^6(B_2)}+\norm{H}_{L^6(B_2)}
    \right).
\end{align*}
Here $v$ has a continuous representative on $B_1$, for which the estimate holds pointwise. The same estimate holds for finite-dimensional vector-valued functions by applying the scalar estimate to all linear functionals of norm one.
\end{lemma}

\begin{proposition}[Initial tangent decay]\label{prop:u-rminushalf}
There exists $C>0$ such that
\begin{align}\label{eq:u-rminushalf}
    \abs{u(x)}\leqslant \frac C{\abs x^{1/2}}
    \qquad (\abs x\geqslant R_2)
\end{align}
for some sufficiently large $R_2$.
\end{proposition}

\begin{proof}
Let $R_2=2\max\{R_1,4\}$. Fix $x_0$ with $r_0:=\abs{x_0}\geqslant R_2$ and set $\rho=r_0/8$. Then $B_{2\rho}(x_0)\subset \Omega_{R_1}$ and $\abs x\asymp r_0\asymp \rho$ on this ball. Define the rescaled function
\begin{align*}
    v(y):=u(x_0+\rho y),
    \qquad y\in B_2.
\end{align*}
Then
\begin{align*}
    \Delta_y v(y)=\rho^2\Delta_x u(x_0+\rho y)=:H(y).
\end{align*}
By \eqref{eq:tangent-after-z2},
\begin{align*}
    \abs{H(y)}
    \leqslant C\abs{v(y)}+C\rho^{-2}
    \qquad (y\in B_2).
\end{align*}
Therefore
\begin{align*}
    \norm{H}_{L^6(B_2)}
    \leqslant C\norm{v}_{L^6(B_2)}+C\rho^{-2}.
\end{align*}
Lemma~\ref{lem:local-L6-Linfty} yields
\begin{align*}
    \norm{v}_{L^\infty(B_1)}
    \leqslant C\norm{v}_{L^6(B_2)}+C\rho^{-2}.
\end{align*}
Since $u=P_{T}(Q-Q_{\infty})\in D^{1,2}(\Omega;T)\subset L^6(\Omega;T)$,
\begin{align*}
    \norm{v}_{L^6(B_2)}
    =\rho^{-1/2}\norm{u}_{L^6(B_{2\rho}(x_0))}
    \leqslant C\rho^{-1/2}.
\end{align*}
Thus by continuity $\abs{u(x_0)}=\abs{v(0)}\leqslant C r_0^{-1/2}$, proving \eqref{eq:u-rminushalf}.
\end{proof}

Next we improve the gradient decay. The following estimate is obtained by scaling from the interior $W^{2,4}$ estimate and the embedding $W^{2,4}(B_{3/2})\hookrightarrow C^1(\overline{B_1})$ in dimension three (see \cite[Chapter~9]{GilbargTrudinger2001} and \cite[Chapter~6]{Evans2010}).

\begin{lemma}[Interior gradient estimate]\label{lem:gradient-estimate}
Let $\rho>0$. If $\Delta v=H$ in $B_{2\rho}(x_0)$ for $v$ of class $C^2$, scalar or vector-valued, then
\begin{align*}
    \sup_{B_\rho(x_0)}\abs{\nabla v}
    \leqslant C\left(
    \rho^{-1}\sup_{B_{2\rho}(x_0)}\abs v
    +\rho\sup_{B_{2\rho}(x_0)}\abs H
    \right).
\end{align*}
\end{lemma}

\begin{proposition}[Improved gradient bound for the tangent coordinate]\label{prop:grad-u-rminus32}
There exist $C>0$ and $R_3\geqslant R_2$ such that
\begin{align}\label{eq:grad-u-rminus32}
    \abs{\nabla u(x)}\leqslant \frac C{\abs x^{3/2}}
    \qquad (\abs x\geqslant R_3).
\end{align}
\end{proposition}

\begin{proof}
Combining \eqref{eq:tangent-after-z2} with \eqref{eq:u-rminushalf} gives
\begin{align*}
    \abs{\Delta u(x)}\leqslant C\abs x^{-5/2}
    \qquad (\abs x\geqslant R_2).
\end{align*}
For $\abs{x_0}\geqslant R_3:=2R_2$, apply Lemma~\ref{lem:gradient-estimate} on $B_{2\rho}(x_0)$, with $\rho=\abs{x_0}/8$. On this ball $\abs x\asymp \abs{x_0}$, so
\begin{align*}
    \abs{\nabla u(x_0)}
    \leqslant C\left(
    \rho^{-1}\rho^{-1/2}+\rho\rho^{-5/2}
    \right)
    \leqslant C\rho^{-3/2}
    \leqslant C\abs{x_0}^{-3/2}.
\end{align*}
\end{proof}

\subsection{Second normal improvement and final Green representation}

We now return to the massive inequality \eqref{eq:N-prime}. From \eqref{eq:grad-u-rminus32},
\begin{align*}
    \abs{\nabla u(x)}^2\leqslant C\abs x^{-3}.
\end{align*}
Therefore Lemma~\ref{lem:kato-absorption} gives
\begin{align*}
    \left(-\eps^2\Delta+\frac\mu2\right)\abs z
    \leqslant C\abs x^{-3}.
\end{align*}
Using Lemma~\ref{lem:exterior-comparison} with $p=3$ and taking $R_4>R_3$ sufficiently large, we obtain the second normal improvement:
\begin{align}\label{eq:z-rminus3}
    \abs{z(x)}\leqslant \frac C{\abs x^3}
    \qquad (\abs x\geqslant R_4).
\end{align}
Combining this with \eqref{eq:u-rminushalf} in the tangential estimate \eqref{eq:tangent-ineq}, we obtain
\begin{align*}
    \abs{\Delta u(x)}
    \leqslant C\left(\abs{x}^{-1/2}\abs{x}^{-3}+\abs{x}^{-6}\right)
    \leqslant C\abs x^{-7/2}
    \qquad (\abs x\geqslant R_4).
\end{align*}
It remains to convert the decay of $\Delta u$ into the desired $\abs x^{-1}$ decay for $u$.

Choose the orthonormal basis $E_i=(e_i\otimes e_3+e_3\otimes e_i)/\sqrt2$, $i=1,2$, of $T$. Write
\begin{align}\label{eq:u-components}
    u(x)=u_1(x)E_1+u_2(x)E_2.
\end{align}
Because $T$ is fixed and finite-dimensional,
\begin{align*}
    \abs u^2=\abs{u_1}^2+\abs{u_2}^2,
    \qquad
    \abs{\Delta u}^2=\abs{\Delta u_1}^2+\abs{\Delta u_2}^2.
\end{align*}
Thus, for $\abs x\geqslant R_4$, each scalar component satisfies
\begin{align}\label{eq:scalar-component-Poisson}
    \Delta u_i=h_i,
    \qquad
    \abs{h_i(x)}\leqslant C\abs x^{-7/2}
    \qquad (i=1,2).
\end{align}
The passage from $u$ to $u_i$ is only a choice of coordinates in the vector space $T$; no tensorial information is lost.

We use the exterior Green representation for the scalar equation. Let $R\geqslant R_4$ be fixed and set $\Omega_R:=\{\abs x>R\}$. Let $G_R(x,y)$ be the Dirichlet Green function for $-\Delta$ in $\Omega_R$, vanishing on $\partial B_R$ and at infinity. For $x\in\overline{\Omega_R}$ and $y\in\Omega_R$, $x\ne y$, we have
\begin{align}\label{eq:Green-bound}
    0\leqslant G_R(x,y)\leqslant \frac{1}{4\pi\abs{x-y}}.
\end{align}
This follows by comparison with the fundamental solution in $\R^3$ (see \cite[Chapter~2]{GilbargTrudinger2001}). Since $h_i\in L^1(\Omega_R)\cap L^\infty(\Omega_R)$, we may write
\begin{align*}
    u_i(x)=H_i(x)-\int_{\Omega_R}G_R(x,y)h_i(y)\,\diff y,
\end{align*}
where $H_i$ is harmonic in $\Omega_R$, satisfies $H_i=u_i$ on $\partial B_R$, and $H_i(x)\to0$ as $\abs x\to\infty$. Indeed, the integral defines a continuous function on $\overline{\Omega_R}$ vanishing on the sphere and at infinity. To see this, note that the contribution from $\abs{x-y}<\delta$ is uniformly $O(\delta^2)$ by \eqref{eq:Green-bound}, and on the complement we use dominated convergence. Its distributional Laplacian is $-h_i$ by Fubini's theorem and the defining property of $G_R$. Adding the integral to $u_i$ therefore gives the required $H_i$.

We first estimate the harmonic part. Let
\begin{align*}
    B_i:=\sup_{\partial B_R}\abs{u_i}<\infty.
\end{align*}
Since $R\abs x^{-1}$ is harmonic in $\Omega_R$, equals $1$ on $\partial B_R$, and tends to zero at infinity, the maximum principle applied to $\pm H_i-B_iR\abs x^{-1}$ gives
\begin{align}\label{eq:H-estimate}
    \abs{H_i(x)}\leqslant B_i\frac R{\abs x}
    \qquad (\abs x\geqslant R).
\end{align}

It remains to estimate the Green potential. By \eqref{eq:Green-bound} and \eqref{eq:scalar-component-Poisson}, for $r:=\abs x\geqslant 2R$,
\begin{align}\label{eq:potential-start}
    \left|\int_{\Omega_R}G_R(x,y)h_i(y)\,\diff y\right|
    \leqslant C\int_{\abs y>R}\frac{\abs y^{-7/2}}{\abs{x-y}}\,\diff y.
\end{align}
Split the integral into three regions.

If $R<\abs y\leqslant r/2$, then $\abs{x-y}\geqslant r/2$, and hence
\begin{align*}
    \int_{R<\abs y\leqslant r/2}\frac{\abs y^{-7/2}}{\abs{x-y}}\,\diff y
    \leqslant \frac Cr\int_R^\infty s^{-7/2}s^2\,\diff s
    \leqslant \frac Cr.
\end{align*}
If $r/2\leqslant \abs y\leqslant 2r$, then $\abs y^{-7/2}\leqslant Cr^{-7/2}$, while
\begin{align*}
    \int_{r/2\leqslant \abs y\leqslant2r}\frac{\diff y}{\abs{x-y}}
    \leqslant \int_{B_{3r}(x)}\frac{\diff y}{\abs{x-y} }
    =C r^2.
\end{align*}
Therefore
\begin{align*}
    \int_{r/2\leqslant \abs y\leqslant 2r}\frac{\abs y^{-7/2}}{\abs{x-y}}\,\diff y
    \leqslant C r^{-7/2}r^2
    =C r^{-3/2}.
\end{align*}
Finally, if $\abs y\geqslant2r$, then $\abs{x-y}\geqslant \abs y/2$, and
\begin{align}\label{eq:far-potential}
    \int_{\abs y\geqslant2r}\frac{\abs y^{-7/2}}{\abs{x-y}}\,\diff y
    \leqslant C\int_{2r}^\infty s^{-7/2}s^{-1}s^2\,\diff s
    =C\int_{2r}^\infty s^{-5/2}\,\diff s
    \leqslant Cr^{-3/2}.
\end{align}
Combining \eqref{eq:potential-start} with these three estimates, we obtain
\begin{align*}
    \left|\int_{\Omega_R}G_R(x,y)h_i(y)\,\diff y\right|
    \leqslant \frac C{\abs x}.
\end{align*}
Together with \eqref{eq:H-estimate}, this proves
\begin{align*}
    \abs{u_i(x)}\leqslant \frac C{\abs x}
    \qquad (\abs x\geqslant 2R,\ i=1,2).
\end{align*}
Using \eqref{eq:u-components}, we conclude
\begin{align}\label{eq:u-rminus1}
    \abs{u(x)}\leqslant \frac C{\abs x}
    \qquad (\abs x\geqslant 2R).
\end{align}

We can now complete the proof of the far-field estimate.

\begin{theorem}[Far-field convergence rate]\label{thm:far-field-rate}
Let $Q\in \Qinf+D^{1,2}(\Omega;\Szero)$ be a smooth finite-energy solution of \eqref{eq:LdG}. Then there exist $C>0$ and $R>1$ such that
\begin{align*}
    \abs{Q(x)-\Qinf}\leqslant \frac C{\abs x}
    \qquad (\abs x\geqslant R).
\end{align*}
\end{theorem}

\begin{proof}
Testing the equation against smooth compactly supported fields and using Proposition~\ref{prop:space-equivariance}, we see that the preceding estimates apply to $Q$. Let $R$ be twice the radius used in the Green representation. For $\abs x\geqslant R$ we write
\begin{align*}
    Q(x)-\Qinf=u(x)+\Gamma(u(x))+z(x).
\end{align*}
By \eqref{eq:u-rminus1}, $\abs u\leqslant C\abs x^{-1}$. By \eqref{eq:Gamma-estimates},
\begin{align*}
    \abs{\Gamma(u)}\leqslant C\abs u^2\leqslant C\abs x^{-2}.
\end{align*}
By \eqref{eq:z-rminus3}, $\abs z\leqslant C\abs x^{-3}$. Therefore
\begin{align*}
    \abs{Q(x)-\Qinf}
    \leqslant \abs u+\abs{\Gamma(u)}+\abs z
    \leqslant C\abs x^{-1}.
\end{align*}
\end{proof}

\begin{proof}[Proof of Theorem~\ref{Far-field Decay}]
For $\varphi\in C_c^\infty(\Omega^\circ;\Szero)$ the perturbations $Q+t\varphi$ preserve the boundary and far-field conditions. The first variation gives \eqref{eq:LdG} weakly in $\Omega^\circ$. Applying Theorem~\ref{thm:far-field-rate} to the smooth interior representative gives the result.
\end{proof}

\section{Symmetry-improved quadrupolar decay}
\label{sec:symmetry-quadrupolar-decay}

We first work with a smooth $\Szero$-valued field $Q$ in a sufficiently distant exterior region. In the vacuum graph coordinates of Section~2 we write
\begin{align}\label{eq:S3-vacuum-coordinates}
    Q(x)-Q_\infty=u(x)+\Gamma(u(x))+z(x),
    \qquad u(x)\in T_{Q_\infty}\mathcal U_*,\quad z(x)\in N_{Q_\infty}\mathcal U_*,
\end{align}
where $N_{Q_\infty}\mathcal U_*=(T_{Q_\infty}\mathcal U_*)^\perp$. For the preliminary improvement, we use the estimates of Section~2 on this same exterior region. Thus we assume that, for all sufficiently large $|x|$,
\begin{align}\label{eq:S3-section2-input-decay}
    |Q(x)-Q_\infty|\leqslant C|x|^{-1},
    \qquad
    |\nabla Q(x)|\leqslant C|x|^{-1},
\end{align}
\begin{align}\label{eq:S3-tangent-equation-input}
    |\Delta u|\leqslant C\bigl(|u||z|+|z|^2\bigr),
\end{align}
and, in the weak sense,
\begin{align}\label{eq:S3-massive-kato-input}
    -\varepsilon^2\Delta |z|+\frac{\mu}{2}|z|
    \leqslant C|\nabla u|^2,
\end{align}
for some $\mu>0$. We verify these assumptions in the proof of Theorem~\ref{thm:S3-symmetry-improved-decay}. We fix $\varepsilon\in(0,\infty)$ except in Remark~\ref{rem:S3-finite-vs-infinite-L}. All constants below may depend on $\varepsilon$, the material constants, the solution under consideration, and the chosen exterior radius. In the finite multiple-colloid setting, they may also depend on the fixed number of colloids and on the particle configuration. For the collinear configuration considered in Section~\ref{sec:n-colloid-variational-decoupling}, they may therefore depend on $n$ and $d$. No quadrupolar estimate in this section is asserted to be uniform as $\varepsilon\to\infty$, $d\to\infty$, or $n\to\infty$.

We choose the tangent basis
\begin{align*}
    E_1=e_1\otimes e_3+e_3\otimes e_1,
    \qquad
    E_2=e_2\otimes e_3+e_3\otimes e_2.
\end{align*}
Then every tangent field is written uniquely as
\begin{align}\label{eq:S3-u-components}
    u=u_1E_1+u_2E_2.
\end{align}
In this basis $u_1=Q_{13}$ and $u_2=Q_{23}$. The corresponding coefficients in the orthonormal basis of \eqref{eq:u-components} are $\sqrt 2\,u_1$ and $\sqrt 2\,u_2$. Hence $|u|^2=2(u_1^2+u_2^2)$. The Laplacian acts componentwise in either basis.

\begin{lemma}[Exterior comparison with massive algebraic barriers]
\label{lem:S3-massive-comparison}
Let $\lambda>0$, $R>0$, $A\in\R$, and let $W\geqslant0$ satisfy $W\in C(E_R)\cap H^1_{\mathrm{loc}}(E_R)$, where $E_R:=\{x\in\R^3:|x|>R\}$. Assume that $W(x)\to0$ as $|x|\to\infty$ and that, in the weak sense,
\begin{align*}
    (-\eps^2\Delta+\lambda)W\leqslant A\psi(|x|)
    \qquad\text{in }E_R,
\end{align*}
where either $\psi(r)=r^{-p_0}$ with $p_0>0$, or $\psi(r)=r^{-p_0}(\log r)^m$ with $p_0>0$ and $m\geqslant0$. In the logarithmic case we assume $R\geqslant1$. Then there exist $R_1>R$ and $C>0$ such that
\begin{align*}
    W(x)\leqslant C\psi(|x|)\qquad (|x|\geqslant R_1).
\end{align*}
\end{lemma}

\begin{proof}
For the stated functions $\psi$, one has $\Delta\psi(r)=O(r^{-2}\psi(r))$ as $r\to\infty$. Hence, after choosing $R_1>\max\{R,1\}$ sufficiently large,
\begin{align*}
    (-\eps^2\Delta+\lambda)\psi(|x|)\geqslant \frac{\lambda}{2}\psi(|x|)
    \qquad\text{in }E_{R_1}.
\end{align*}
Choose $B\geqslant \max\{1,2A/\lambda\}$ and enlarge $B$ if necessary so that $W\leqslant B\psi$ on $\partial B_{R_1}$. For fixed $\delta>0$ and $S$ large, the weak maximum principle applied on $R_1<|x|<S$ to $W-B\psi-\delta$ gives $W\leqslant B\psi+\delta$. Letting $S\to\infty$ and then $\delta\downarrow0$ proves the claim.
\end{proof}

\begin{lemma}[A preliminary improvement from the $O(|x|^{-1})$ estimate]\label{lem:S3-preliminary-improvement}
Under the assumptions \eqref{eq:S3-section2-input-decay}--\eqref{eq:S3-massive-kato-input}, there exists $R_0>1$ such that, for $|x|\geqslant R_0$,
\begin{align}\label{eq:S3-prelim-z2}
    |z(x)|\leqslant C|x|^{-2},
\end{align}
\begin{align}\label{eq:S3-prelim-grad-u2}
    |\nabla u(x)|\leqslant C|x|^{-2},
\end{align}
and
\begin{align}\label{eq:S3-prelim-delta-u5}
    |\Delta u(x)|\leqslant C|x|^{-5}.
\end{align}
\end{lemma}

\begin{proof} The radius $R_{0}$ is enlarged several times below. From \eqref{eq:S3-section2-input-decay} and \eqref{eq:S3-vacuum-coordinates},
\begin{align}\label{eq:S3-u-z-one}
    |u(x)|\leqslant C|x|^{-1},
    \qquad
    |\nabla u(x)|\leqslant C|x|^{-1}
\end{align}
for $|x|$ sufficiently large, since $u=P_T(Q-Q_\infty)$. Moreover, $z\to0$ and $|z|\in C(E_R)\cap H^1_{\mathrm{loc}}(E_R)$ for large $R$. Applying Lemma~\ref{lem:S3-massive-comparison} to \eqref{eq:S3-massive-kato-input} with $\psi(r)=r^{-2}$ gives \eqref{eq:S3-prelim-z2}. Indeed,
\begin{align*}
    \left(-\varepsilon^2\Delta+\frac{\mu}{2}\right)|x|^{-2}
    =-2\varepsilon^2|x|^{-4}+\frac{\mu}{2}|x|^{-2}
    \geqslant \frac{\mu}{4}|x|^{-2}
\end{align*}
for $|x|$ sufficiently large, which is the elementary barrier computation used in the comparison argument. 

Using \eqref{eq:S3-tangent-equation-input}, \eqref{eq:S3-u-z-one}, and \eqref{eq:S3-prelim-z2}, we obtain
\begin{align}\label{eq:S3-delta-u3}
    |\Delta u(x)|\leqslant C\bigl(|x|^{-1}|x|^{-2}+|x|^{-4}\bigr)
    \leqslant C|x|^{-3}.
\end{align}
Let $r=|x|$ and take $\rho=r/8$. For $r$ large, $B_{2\rho}(x)$ lies in the exterior region where the preceding estimates hold, and $3r/4<|y|<5r/4$ for $y\in B_{2\rho}(x)$. Applying Lemma~\ref{lem:gradient-estimate} at $x$ gives
\begin{align}\label{eq:S3-standard-gradient-estimate}
    |\nabla u(x)|
    \leqslant C\rho^{-1}\|u\|_{L^\infty(B_{2\rho}(x))}
       +C\rho\|\Delta u\|_{L^\infty(B_{2\rho}(x))}.
\end{align}
Combining \eqref{eq:S3-standard-gradient-estimate}, \eqref{eq:S3-u-z-one}, and \eqref{eq:S3-delta-u3} yields
\begin{align*}
    |\nabla u(x)|\leqslant C r^{-1}r^{-1}+Cr r^{-3}\leqslant Cr^{-2},
\end{align*}
which proves \eqref{eq:S3-prelim-grad-u2}.

In fact, after obtaining \eqref{eq:S3-prelim-grad-u2}, we can improve \eqref{eq:S3-prelim-z2}. Substituting \eqref{eq:S3-prelim-grad-u2} into the massive inequality \eqref{eq:S3-massive-kato-input} and applying Lemma~\ref{lem:S3-massive-comparison} with $\psi(r)=r^{-4}$, we obtain
\begin{align}\label{eq:S3-prelim-z4}
    |z(x)|\leqslant C|x|^{-4}.
\end{align}
Finally, \eqref{eq:S3-tangent-equation-input}, \eqref{eq:S3-u-z-one}, and \eqref{eq:S3-prelim-z4} imply
\begin{align*}
    |\Delta u(x)|\leqslant C\bigl(|x|^{-1}|x|^{-4}+|x|^{-8}\bigr)
    \leqslant C|x|^{-5}.
\end{align*}
This proves \eqref{eq:S3-prelim-delta-u5}.
\end{proof}

We next isolate the potential-theoretic estimate which converts $|\Delta u|=O(|x|^{-5})$, together with symmetry, into the first quadrupolar bound. The borderline logarithm appears because the truncated absolute second moment of a source of size $O(|x|^{-5})$ grows at most logarithmically in three dimensions.

\begin{lemma}[Newtonian potential with vanishing monopole and dipole moments]\label{lem:S3-newtonian-borderline}
Let $R>e$, $E_R=\{x\in\mathbb R^3:|x|>R\}$, and let $f:E_R\to\mathbb C$ be measurable. Assume that, for some $q\geqslant5$,
\begin{align*}
    |f(x)|\leqslant C_f |x|^{-q}\qquad (|x|>R),
\end{align*}
and that for every $\rho>R$,
\begin{align}\label{eq:S3-truncated-moments}
    \int_{R<|y|<\rho} f(y)\,\diff y=0,
    \qquad
    \int_{R<|y|<\rho} y_j f(y)\,\diff y=0,
    \quad j=1,2,3.
\end{align}
Define
\begin{align}\label{eq:S3-newtonian-definition}
    \mathcal N f(x)=-\frac{1}{4\pi}\int_{|y|>R}\frac{f(y)}{|x-y|}\,\diff y.
\end{align}
Then $\mathcal N f$ is continuous on $\R^3$ and satisfies
$\Delta\mathcal N f=f$ in $E_R$ in the sense of distributions.
Moreover, for $|x|\geqslant4R$,
\begin{align}\label{eq:S3-newtonian-q5}
    |\mathcal N f(x)|\leqslant C C_f |x|^{-3}\log |x|,
    \qquad q=5,
\end{align}
while
\begin{align}\label{eq:S3-newtonian-qgreater5}
    |\mathcal N f(x)|\leqslant C C_f |x|^{-3},
    \qquad q>5.
\end{align}
Here $C$ depends only on $q$ and $R$.
\end{lemma}

\begin{proof}
Extending $f$ by zero, we have $f\in L^1(\R^3)\cap L^\infty(\R^3)$. The contribution of $|x-y|<\delta$ to \eqref{eq:S3-newtonian-definition} is bounded in absolute value by $\delta^2\|f\|_\infty/2$, uniformly in $x$. The remaining integral is continuous by dominated convergence. This proves absolute convergence and continuity. The identity $\Delta\mathcal N f=f$ follows by Fubini's theorem and the normalization $\Delta[-(4\pi|x|)^{-1}]=\delta_0$.

Fix $x\in E_R$ and set $r=|x|\geqslant4R$. Split the integral into
\begin{align*}
    D_1=\{R<|y|<r/2\},\qquad
    D_2=\{r/2\leqslant |y|\leqslant 2r\},\qquad
    D_3=\{|y|>2r\}.
\end{align*}
For $y\in D_1$, Taylor's formula gives
\begin{align*}
    \frac1{|x-y|}
    =\frac1r+\frac{x\cdot y}{r^3}+\mathcal R(x,y),
    \qquad
    |\mathcal R(x,y)|\leqslant C\frac{|y|^2}{r^3}.
\end{align*}
Since $D_1$ is one of the truncated annuli appearing in \eqref{eq:S3-truncated-moments}, the contributions of $r^{-1}$ and $r^{-3}x\cdot y$ vanish. Therefore
\begin{align}\label{eq:S3-near-estimate}
    \left|\int_{D_1}\frac{f(y)}{|x-y|}\,\diff y\right|
    &\leqslant C r^{-3}\int_{D_1}|y|^2 |f(y)|\,\diff y  \\
    &\leqslant C C_f r^{-3}\int_R^{r/2}s^{4-q}\,\diff s.
\end{align}
If $q=5$, the last integral is bounded by $C\log r$. If $q>5$, it is bounded uniformly in $r$.

For the middle region, $|f(y)|\leqslant 2^q C_f r^{-q}$ on $D_2$. Also
\begin{align*}
    \int_{D_2}\frac{\diff y}{|x-y|}
    \leqslant \int_{\overline{B_{3r}(x)}}\frac{\diff y}{|x-y|}
    =4\pi\int_0^{3r}s\,\diff s
    \leqslant Cr^2.
\end{align*}
Thus
\begin{align}\label{eq:S3-middle-estimate}
    \left|\int_{D_2}\frac{f(y)}{|x-y|}\,\diff y\right|
    \leqslant C C_f r^{2-q}.
\end{align}
In the far region, $|x-y|\geqslant |y|/2$, so
\begin{align}\label{eq:S3-far-estimate}
    \left|\int_{D_3}\frac{f(y)}{|x-y|}\,\diff y\right|
    \leqslant C C_f\int_{2r}^{\infty}s^{-1}s^{-q}s^2\,\diff s
    \leqslant C C_f r^{2-q}.
\end{align}
Combining \eqref{eq:S3-near-estimate}, \eqref{eq:S3-middle-estimate}, and \eqref{eq:S3-far-estimate} gives \eqref{eq:S3-newtonian-q5} and \eqref{eq:S3-newtonian-qgreater5}.
\end{proof}

\begin{lemma}[Exterior harmonic part under quadrupolar symmetry]\label{lem:S3-harmonic-part}
Let $R>0$ and let $h:E_R\to\mathbb C$ be harmonic, continuous up to
$\partial B_R$, with $h(x)\to0$ as $|x|\to\infty$. Assume that its
spherical harmonic components of degrees zero and one vanish. Equivalently, for
each $s>R$,
\[
 \int_{\mathbb S^2} h(s\omega)\,\diff\sigma(\omega)=0,\qquad
 \int_{\mathbb S^2} \omega_j h(s\omega)\,\diff\sigma(\omega)=0
 \quad (j=1,2,3).
\]
Then
\begin{align}\label{eq:S3-harmonic-r3}
    |h(x)|\leqslant C_h |x|^{-3}
\end{align}
for $|x|\geqslant 2R$. One may take
$C_h=C R^3\max_{\partial B_R}|h|$ with an absolute constant $C$.
\end{lemma}

\begin{proof}
The functions $1,\omega_1,\omega_2,\omega_3$ span the direct sum of the two indicated
spaces. Set $M=\max_{\partial B_R}|h|$. It suffices to estimate
$v=\operatorname{Re}(e^{-i\alpha}h)$ uniformly in $\alpha$, since at
each evaluation point the phase can be chosen so that $v=|h|$.
Comparison of $\pm v$ with $MR/|x|$ gives $|v|\leqslant M$ in $E_R$.

Choose a fixed smooth radial cut-off $\chi$ on $\mathbb R^3$, zero on
$B_{3/2}$ and one in a neighborhood of $\{|x|\geqslant2\}$.
Extend $W=\chi(x/R)v$ by zero across the inner sphere. Then $W$ is
smooth and $F=\Delta W$ is supported in $3R/2\leqslant|x|\leqslant2R$.
There $|\nabla v|\leqslant CM/R$ by Lemma~\ref{lem:gradient-estimate}
with $\rho=R/16$. The product rule gives $|F|\leqslant CM/R^2$.

For $P=1$ or $P(x)=x_j$, choose $\eta\in C_c^\infty(\mathbb R^3)$
radial and equal to one near $\overline B_{2R}$. Then
\[
 \int_{\mathbb R^3}PF=\int_{\mathbb R^3}W\,\Delta(\eta P)=0.
\]
Indeed, $\Delta(\eta P)$ vanishes on $B_{2R}$ and is a radial factor
times $P$. On its support $W=v$, so the last integral vanishes by
the stated orthogonality on each sphere.

For $r=|x|\geqslant4R$, subtract $1/r+(x\cdot y)/r^3$ from the
Newton kernel. As in \eqref{eq:S3-near-estimate}, the resulting
potential satisfies
\[
 |V(x)|\leqslant C r^{-3}\int_{B_{2R}}|y|^2|F(y)|\,\diff y
 \leqslant C M R^3 r^{-3},
 \qquad V(x)=-\frac1{4\pi}\int_{\mathbb R^3}\frac{F(y)}{|x-y|}\,\diff y .
\]
Since $\Delta V=F$, the entire harmonic function $W-V$ tends to zero
at infinity and hence vanishes. Thus the estimate holds for $v$ when
$r\geqslant4R$. For $2R\leqslant r\leqslant4R$ use
$|v|\leqslant M\leqslant64MR^3r^{-3}$. Taking the phase at $x$
proves \eqref{eq:S3-harmonic-r3}.
\end{proof}

We now verify that the symmetries imposed in the single-colloid and finite multiple-colloid settings annihilate the monopole and dipole moments required in Lemma~\ref{lem:S3-newtonian-borderline}.

\begin{lemma}[Moment cancellation from symmetry]\label{lem:S3-moment-cancellation}
Let $R>0$ and $\rho>R$. Each symmetry identity below is understood almost everywhere for each fixed transformation. The following assertions hold.
\begin{enumerate}
\item Suppose a complex-valued function $f\in L^{1}(\{R<|x|<\rho\})$ satisfies
\begin{align*}
    f(R_\theta x)=e^{i\theta}f(x)\quad\text{for all }\theta\in[0,2\pi),
    \qquad
    f(x_1,x_2,-x_3)=-f(x_1,x_2,x_3).
\end{align*}
Then
\begin{align}\label{eq:S3-single-moments-zero}
    \int_{R<|y|<\rho}f(y)\,\diff y=0,
    \qquad
    \int_{R<|y|<\rho}y_jf(y)\,\diff y=0,
    \quad j=1,2,3.
\end{align}

\item Suppose a real-valued function $f\in L^{1}(\{R<|x|<\rho\})$ has one of the following parity patterns:
\begin{align}\label{eq:S3-double-parity-patterns}\begin{aligned}
    f(-x_1,x_2,x_3)&=-f(x_1,x_2,x_3),\\
    f(x_1,-x_2,x_3)&=f(x_1,x_2,x_3),\\
    f(x_1,x_2,-x_3)&=-f(x_1,x_2,x_3),
    \end{aligned}
\end{align}
or
\begin{align}\label{eq:S3-double-parity-patterns-second}
\begin{aligned}
    f(-x_1,x_2,x_3)&=f(x_1,x_2,x_3),\\
    f(x_1,-x_2,x_3)&=-f(x_1,x_2,x_3),\\
    f(x_1,x_2,-x_3)&=-f(x_1,x_2,x_3).
    \end{aligned}
\end{align}
Then \eqref{eq:S3-single-moments-zero} also holds.
\end{enumerate}
\end{lemma}

\begin{proof}
For the first assertion, let $A_{R,\rho}=\{R<|y|<\rho\}$. Since $A_{R,\rho}$ is rotation invariant, the integral
\begin{align*}
    I=\int_{A_{R,\rho}}f(y)\,\diff y
\end{align*}
satisfies $I=e^{i\theta}I$ for all $\theta$. Taking, for instance, $\theta=\pi/2$ gives $I=0$. For the first moments, define
\begin{align*}
    M_j=\int_{A_{R,\rho}}y_jf(y)\,\diff y.
\end{align*}
For $j=1,2$, the factor $y_j$ is even under $y_3\mapsto -y_3$, whereas $f$ is odd under that reflection. Hence $M_1=M_2=0$. For $j=3$, the factor $y_3$ is invariant under rotations about the $y_3$-axis, and therefore $M_3=e^{i\theta}M_3$ for all $\theta$. Thus $M_3=0$.

For the second assertion, $f$ is odd in $y_3$ in both parity patterns. Hence the integrals of $f$, $y_1 f$ and $y_2 f$ vanish. The integrand $y_3 f$ is odd in $y_1$ in \eqref{eq:S3-double-parity-patterns} and in $y_2$ in \eqref{eq:S3-double-parity-patterns-second}. Thus the last moment also vanishes.
\end{proof}

\begin{proposition}[First quadrupolar improvement with a logarithm]\label{prop:S3-first-log-improvement}
Assume that $Q$ is smooth in an exterior region where \eqref{eq:S3-vacuum-coordinates} and \eqref{eq:S3-prelim-delta-u5} hold and $|Q(x)-Q_\infty|\leqslant C|x|^{-1}$. Suppose that one of the following two conditions is satisfied.
\begin{enumerate}
\item the single-colloid symmetries $R_\theta\star Q=Q$ for all $\theta\in[0,2\pi)$ and $S_z\star Q=Q$, where $S_z=\operatorname{diag}(1,1,-1)$, hold;
\item the physical domain is a finite multiple-colloid exterior domain: for some fixed $2\leqslant n<\infty$,
\begin{align*}
    \Omega_{\mathcal P}
    :=\mathbb R^3\setminus\bigcup_{i=1}^n B_1(p_i),
    \qquad
    \mathcal P:=\{p_1,\ldots,p_n\},
\end{align*}
the balls are pairwise disjoint, the center set satisfies
\begin{align*}
    S_\alpha\mathcal P=\mathcal P,
    \qquad \alpha=x,y,z,
\end{align*}
and
\begin{align*}
    S_\alpha\star Q=Q,
    \qquad \alpha=x,y,z,
\end{align*}
where
\begin{align*}
    S_x=\operatorname{diag}(-1,1,1),\quad
    S_y=\operatorname{diag}(1,-1,1),\quad
    S_z=\operatorname{diag}(1,1,-1).
\end{align*}
\end{enumerate}
Then there exists $R_1>0$ such that
\begin{align}\label{eq:S3-u-r3-log}
    |u(x)|\leqslant C|x|^{-3}\log |x|,
    \qquad |x|\geqslant R_1.
\end{align}
\end{proposition}

\begin{proof}
Choose $R>\mathrm e$ so large that $\overline{E_R}$ lies in the smooth exterior region and the preceding estimates hold there. In the finite multiple-colloid case we also take $R>\max_i|p_i|+2$. For each fixed symmetry, the identity holds almost everywhere and hence, by continuity, pointwise in $E_R$. By orthogonal projection, $|u|\leqslant |Q-Q_\infty|\to0$ at infinity.

First consider the single-colloid case. Since $u_j=Q_{j3}$ for $j=1,2$, the tangent part inherits the same equivariance. Set
\begin{align*}
    w=u_1+i u_2.
\end{align*}
The tensors $E_1,E_2$ transform under axial rotations as the standard horizontal vector representation. Therefore
\begin{align}\label{eq:S3-w-single-symmetry}
    w(R_\theta x)=e^{i\theta}w(x).
\end{align}
Moreover, $S_zE_jS_z^T=-E_j$ for $j=1,2$, hence
\begin{align}\label{eq:S3-w-odd-z}
    w(x_1,x_2,-x_3)=-w(x_1,x_2,x_3).
\end{align}
Let
\begin{align*}
    g=\Delta w=(\Delta u_1)+i(\Delta u_2).
\end{align*}
The Laplacian commutes with orthogonal transformations, so $g$ satisfies the same symmetries \eqref{eq:S3-w-single-symmetry}--\eqref{eq:S3-w-odd-z}. By \eqref{eq:S3-prelim-delta-u5}, $|g(x)|\leqslant C|x|^{-5}$. Lemma~\ref{lem:S3-moment-cancellation} gives the truncated moment cancellations for $g$. Since the kernel $|x-y|^{-1}$ and the exterior region $E_R$ are invariant under the same rotations and reflections, $\mathcal N g$ satisfies the same symmetries as $g$. Thus Lemma~\ref{lem:S3-newtonian-borderline}, with $q=5$, gives
\begin{align}\label{eq:S3-Ng-log}
    |\mathcal N g(x)|\leqslant C|x|^{-3}\log |x|.
\end{align}
Since $\Delta(\mathcal N g)=g=\Delta w$, the function
\begin{align*}
    h=w-\mathcal N g
\end{align*}
is distributionally harmonic in $E_R$. It is continuous up to
$\partial B_R$ by Lemma~\ref{lem:S3-newtonian-borderline} and tends
to zero at infinity. Weyl's lemma gives classical harmonicity in $E_R$.
The inherited symmetries imply that $h$ changes sign under both the
half-turn about the third axis and reflection across $x_3=0$.
The reflection annihilates the spherical averages of $h,\omega_1 h$
and $\omega_2 h$, while the half-turn annihilates that of $\omega_3 h$.
Lemma~\ref{lem:S3-harmonic-part} therefore yields
\begin{align}\label{eq:S3-h-logless}
    |h(x)|\leqslant C|x|^{-3}.
\end{align}
Combining \eqref{eq:S3-Ng-log} and \eqref{eq:S3-h-logless} gives $|w(x)|\leqslant C|x|^{-3}\log |x|$, which is equivalent to \eqref{eq:S3-u-r3-log}.

We now consider the finite multiple-colloid case. Since $Q_\infty$ is invariant under each reflection and the graph decomposition is uniquely defined near $Q_\infty$, the tangent coordinate $u$ inherits the same three reflection symmetries. Consequently, the coordinate functions in \eqref{eq:S3-u-components} have the following parities:
\begin{align}\label{eq:S3-multi-parity-u1}
\begin{aligned}
    u_1(-x_1,x_2,x_3)&=-u_1(x_1,x_2,x_3),\\
    u_1(x_1,-x_2,x_3)&=u_1(x_1,x_2,x_3),\\
    u_1(x_1,x_2,-x_3)&=-u_1(x_1,x_2,x_3),
\end{aligned}
\end{align}
\begin{align}\label{eq:S3-multi-parity-u2}
\begin{aligned}
    u_2(-x_1,x_2,x_3)&=u_2(x_1,x_2,x_3),\\
    u_2(x_1,-x_2,x_3)&=-u_2(x_1,x_2,x_3),\\
    u_2(x_1,x_2,-x_3)&=-u_2(x_1,x_2,x_3).
\end{aligned}
\end{align}
Indeed, $S_xE_1S_x^T=-E_1$, $S_xE_2S_x^T=E_2$; $S_yE_1S_y^T=E_1$, $S_yE_2S_y^T=-E_2$; and $S_zE_jS_z^T=-E_j$ for $j=1,2$. Let $g_i=\Delta u_i$. Since the Laplacian preserves these parities, $g_1$ has the parity pattern \eqref{eq:S3-double-parity-patterns}, and $g_2$ has the parity pattern \eqref{eq:S3-double-parity-patterns-second}. Lemma~\ref{lem:S3-moment-cancellation} gives the required moment cancellations for each $g_i$. Since the kernel $|x-y|^{-1}$ and $E_R$ are invariant under the three reflections, each $\mathcal N g_i$ has the same parity as $g_i$. Applying Lemma~\ref{lem:S3-newtonian-borderline} to each component gives
\begin{align}\label{eq:S3-multi-Ngi-log}
    |\mathcal N g_i(x)|\leqslant C|x|^{-3}\log |x|,
    \qquad i=1,2.
\end{align}
As above, $h_i=u_i-\mathcal N g_i$ is continuous up to $\partial B_R$,
is harmonic in $E_R$, and vanishes at infinity. It is odd in $x_i$ and in
$x_3$. For each of $1,\omega_1,\omega_2,\omega_3$, at least one of
these two reflections leaves the factor unchanged and reverses the
sign of $h_i$. Thus all four projections vanish on every sphere.
Lemma~\ref{lem:S3-harmonic-part} gives $|h_i(x)|\leqslant C|x|^{-3}$.
Together with \eqref{eq:S3-multi-Ngi-log}, this proves
\eqref{eq:S3-u-r3-log} in the finite multiple-colloid case.
\end{proof}

The logarithmic loss is only temporary. Once $|u|=O(r^{-3}\log r)$ is known, the massive estimate improves the normal error so strongly that the next tangent source has an integrable second moment.

\begin{proposition}[Removal of the logarithm]\label{prop:S3-remove-log}
Under the assumptions of Proposition~\ref{prop:S3-first-log-improvement}, suppose in addition that \eqref{eq:S3-section2-input-decay}--\eqref{eq:S3-massive-kato-input} hold on a common exterior region. Then there exists $R_2>0$ such that
\begin{align}\label{eq:S3-u-final-r3}
    |u(x)|\leqslant C|x|^{-3},
    \qquad |x|\geqslant R_2.
\end{align}
\end{proposition}

\begin{proof}
Set $\rho=|x|/8$. For $y\in B_{2\rho}(x)$, \eqref{eq:S3-u-r3-log} and \eqref{eq:S3-prelim-delta-u5} give $|u(y)|\leqslant C|x|^{-3}\log |x|$ and $|\Delta u(y)|\leqslant C|x|^{-5}$. Applying the gradient estimate \eqref{eq:S3-standard-gradient-estimate} at $x$, we obtain
\begin{align}\label{eq:S3-grad-u-r4-log}
    |\nabla u(x)|\leqslant C|x|^{-4}\log |x|.
\end{align}
Substituting \eqref{eq:S3-grad-u-r4-log} into \eqref{eq:S3-massive-kato-input} gives
\begin{align}\label{eq:S3-z-ineq-r8-log}
    -\varepsilon^2\Delta |z|+\frac{\mu}{2}|z|
    \leqslant C|x|^{-8}(\log |x|)^2.
\end{align}
Applying Lemma~\ref{lem:S3-massive-comparison} to \eqref{eq:S3-z-ineq-r8-log} with $\psi(r)=r^{-8}(\log r)^2$ yields
\begin{align}\label{eq:S3-z-r8-log}
    |z(x)|\leqslant C|x|^{-8}(\log |x|)^2.
\end{align}

Using \eqref{eq:S3-tangent-equation-input}, \eqref{eq:S3-u-r3-log}, and \eqref{eq:S3-z-r8-log}, we find
\begin{align*}
    |\Delta u(x)|
    \leqslant C\bigl(|x|^{-3}\log |x|\, |x|^{-8}(\log |x|)^2
          + |x|^{-16}(\log |x|)^4\bigr)
    \leqslant C|x|^{-11}(\log |x|)^3.
\end{align*}
In particular, $|\Delta u(x)|\leqslant C|x|^{-q}$ with $q=10$ after increasing the constant and radius. We now repeat the representation argument in the proof of Proposition~\ref{prop:S3-first-log-improvement}. The same symmetry arguments imply the truncated moment cancellations for the source $\Delta w$ in the single-colloid case, and for $\Delta u_i$ in the finite multiple-colloid case. Lemma~\ref{lem:S3-newtonian-borderline}, now with $q>5$, gives a Newtonian potential bounded by $C|x|^{-3}$, with no logarithmic loss. The harmonic remainder is again $O(|x|^{-3})$ by Lemma~\ref{lem:S3-harmonic-part}. Hence \eqref{eq:S3-u-final-r3} follows.
\end{proof}

We can now pass from the tangent coordinate back to the full tensor field.

\begin{theorem}[Symmetry-improved finite-$\varepsilon$ decay]\label{thm:S3-symmetry-improved-decay}
Fix $\varepsilon\in(0,\infty)$. The following conclusions hold.
\begin{itemize}
\item \textbf{Single colloid.} Let $\Omega=\mathbb R^3\setminus B_1(0)$ and $\Omega^\circ=\mathbb R^3\setminus\overline{B_1(0)}$. Suppose that $Q$ is a finite-energy smooth solution of the Landau--de Gennes Euler--Lagrange equation in $\Omega^\circ$, with $Q(x)\to Q_\infty$, and that
\begin{align*}
    R_\theta\star Q=Q\quad\text{for all }\theta\in[0,2\pi),
    \qquad
    S_z\star Q=Q,
    \quad S_z=\operatorname{diag}(1,1,-1).
\end{align*}
Then there exist $C>0$ and $R>0$ such that
\begin{align*}
    |Q(x)-Q_\infty|\leqslant C|x|^{-3},
    \qquad |x|\geqslant R.
\end{align*}

\item \textbf{Multiple colloids.} Let $n\geqslant2$ be finite, let
\begin{align*}
    \mathcal P:=\{p_1,\ldots,p_n\},
    \qquad
    \Omega_{\mathcal P}:=\mathbb R^3\setminus\bigcup_{i=1}^n B_1(p_i),
    \qquad
    \Omega_{\mathcal P}^{\circ}:=\mathbb R^3\setminus\bigcup_{i=1}^n \overline{B_1(p_i)},
\end{align*}
and assume that the balls are pairwise disjoint and that
\begin{align*}
    S_\alpha\mathcal P=\mathcal P,
    \qquad \alpha=x,y,z.
\end{align*}
Suppose that $Q$ is a finite-energy smooth solution of the Landau--de Gennes Euler--Lagrange equation in $\Omega_{\mathcal P}^\circ$, with $Q(x)\to Q_\infty$, and that
\begin{align*}
    S_x\star Q=Q,
    \qquad
    S_y\star Q=Q,
    \qquad
    S_z\star Q=Q,
\end{align*}
where
\begin{align*}
    S_x=\operatorname{diag}(-1,1,1),\quad
    S_y=\operatorname{diag}(1,-1,1),\quad
    S_z=\operatorname{diag}(1,1,-1).
\end{align*}
Then there exist constants $C_{\mathcal P}>0$ and $R_{\mathcal P}>0$, which may depend on the fixed solution and particle configuration, such that
\begin{align*}
    |Q(x)-Q_\infty|\leqslant C_{\mathcal P}|x|^{-3},
    \qquad |x|\geqslant R_{\mathcal P}.
\end{align*}
\end{itemize}
\end{theorem}

\begin{proof}
In either case, choose $L_0>1$ so large that all the closed colloidal balls lie in $B_{L_0}$. Set $\widehat Q(y)=Q(L_0y)$ for $|y|>1$. Then $\widehat Q$ has finite energy and satisfies \eqref{eq:LdG} with $\widehat\varepsilon=\varepsilon/L_0$.

We claim that $v=\widehat Q-Q_\infty\in L^6(\Omega^\circ)$. Indeed, let $\chi$ be a smooth cut-off vanishing near $\overline{B_1}$ and equal to one outside $B_2$. For $\delta>0$, $\chi(|v|-\delta)_+$ has compact support since $v\to0$ at infinity. The Sobolev inequality gives
\[
 \|\chi(|v|-\delta)_+\|_{L^6}
 \leqslant C\bigl(\|\nabla v\|_{L^2(\Omega^\circ)}+\|v\|_{L^2(B_2\setminus B_1)}\bigr).
\]
Letting $\delta\downarrow0$ proves the claim, since $\widehat Q$ is smooth near $\partial B_1$. If $Q-Q_\infty\in L^6$ is given instead of the limit at infinity, the claim follows directly by scaling.

The estimates of Section~2 now give \eqref{eq:S3-vacuum-coordinates}--\eqref{eq:S3-massive-kato-input} for $\widehat Q$ sufficiently far out, without any boundary condition on the auxiliary sphere. Returning to $x=L_0y$, we recover the same estimates for $Q$ with possibly different constants. Indeed, $\nabla_y=L_0\nabla_x$ and $\widehat\varepsilon^2\Delta_y=\varepsilon^2\Delta_x$, also in the weak formulation of \eqref{eq:S3-massive-kato-input}. Lemma~\ref{lem:S3-preliminary-improvement} now gives \eqref{eq:S3-prelim-delta-u5}.
Proposition~\ref{prop:S3-remove-log} gives
\begin{align*}
    |u(x)|\leqslant C|x|^{-3}.
\end{align*}
The vacuum graph satisfies $\Gamma(0)=0$ and $D\Gamma(0)=0$, hence
\begin{align*}
    |\Gamma(u(x))|\leqslant C|u(x)|^2\leqslant C|x|^{-6}.
\end{align*}
Moreover, \eqref{eq:S3-z-r8-log} gives
\begin{align*}
    |z(x)|\leqslant C|x|^{-8}(\log |x|)^2\leqslant C|x|^{-3}
\end{align*}
for $|x|$ sufficiently large. Recalling
\begin{align*}
    Q-Q_\infty=u+\Gamma(u)+z,
\end{align*}
we obtain
\begin{align*}
    |Q(x)-Q_\infty|
    \leqslant |u(x)|+|\Gamma(u(x))|+|z(x)|
    \leqslant C|x|^{-3}.
\end{align*}
This proves both assertions.
\end{proof}

\begin{proof}[Proof of Theorem~\ref{Quadrupole Decay}]
By the averaging argument in Section~1, $Q_0$ satisfies \eqref{eq:LdG} weakly. Section~2 gives a smooth interior representative tending to $Q_\infty$ at infinity. It inherits each symmetry by continuity, so the assertion follows from the single-colloid case of Theorem~\ref{thm:S3-symmetry-improved-decay}.
\end{proof}

\begin{remark}[Finite $\varepsilon$ versus the harmonic small-particle limit]\label{rem:S3-finite-vs-infinite-L}
The estimate in Theorem~\ref{thm:S3-symmetry-improved-decay} is a fixed finite-$\varepsilon$ estimate. It should not be interpreted as uniform in the small-particle limit of Alama--Bronsard--Lamy. In that limit, $\varepsilon\to\infty$ with $a,b,c$ fixed. With $r=|x|$, the explicit harmonic profile of \cite[Theorem~1]{AlamaBronsardLamy2016} is
\begin{align*}
    Q_{0,w}
    =s_*\frac{w}{3+w}\frac1{r^3}
      \left(e_r\otimes e_r-\frac13I\right)
      +s_*\left(1-\frac{w}{1+w}\frac1r\right)
      \left(e_z\otimes e_z-\frac13I\right),
\end{align*}
where $w\in(0,\infty]$ is the effective anchoring parameter. The strong anchoring condition considered here corresponds to $w=\infty$, with both fractions involving $w$ interpreted as one.

We include a proof of uniform convergence in the strong anchoring case. As $\varepsilon\to\infty$, the minimizers $Q$ in either the unrestricted or the Saturn-ring class converge uniformly to $Q_{0,\infty}$ on $\{|x|\geqslant1\}$. The following estimates hold uniformly for $\varepsilon\geqslant1$ and for all such minimizers. Comparison with a fixed equivariant lifting equal to $Q_\infty$ outside $B_2$ gives $\|\nabla Q\|_2\leqslant C$. Filling $B_1$ with a fixed smooth extension of the boundary data and applying the Sobolev inequality gives $\|Q-Q_\infty\|_6\leqslant C$. The truncation argument following \eqref{eq:uniform-energy-upper-for-minimizers} applies to both classes and gives $|Q|\leqslant |Q_\infty|$ and $|\Delta Q|\leqslant C\varepsilon^{-2}$. For each fixed $\varepsilon$ we use the continuous representative up to $\partial B_1$, given by local Dirichlet regularity.

Take $\rho=\sqrt{\varepsilon}$ and $R=3\rho+2$. For $|x|\geqslant R$, the mean-value estimate on $B_\rho(x)$ and H\"older's inequality give
\[
 |Q(x)-Q_\infty|\leqslant C(\rho^{-1/2}+\rho^2\varepsilon^{-2}).
\]
The difference $Q-Q_{0,\infty}$ vanishes on the inner boundary of the annulus $1<|x|<R$. Scalar comparison in each unit direction with the barrier $C\varepsilon^{-2}(R^2-|x|^2)$ bounds the error by its maximum on $\partial B_R$ plus $CR^2\varepsilon^{-2}$. Both terms tend to zero, since $Q_{0,\infty}-Q_\infty=O(r^{-1})$. This proves the convergence.

Since $r(Q_{0,\infty}-Q_\infty)\to-Q_\infty$ uniformly in direction, the constant and the starting radius in the quadrupolar estimate cannot both be uniform as $\varepsilon\to\infty$. Otherwise, passing to the limit for Saturn-ring minimizers at each fixed $r$ beyond that radius would give the same estimate for $Q_{0,\infty}$.
\end{remark}

\begin{remark}[Why no better rate follows from these symmetries alone]\label{rem:S3-optimality-symmetry}
The preceding symmetries eliminate the monopole and dipole modes of the Goldstone coordinate, but they do not eliminate all quadrupole modes. We work only outside a ball containing all the particles. In the single-colloid symmetry class, the following tangent harmonic fields are compatible with axial symmetry and the reflection $S_z$:
\begin{align*}
    u_{\mathrm{quad}}(x)
    =\frac{x_3}{|x|^5}
      \left[
      \alpha(x_1E_1+x_2E_2)
      +\beta(-x_2E_1+x_1E_2)
      \right].
\end{align*}
They have size $O(|x|^{-3})$. In the finite multiple-colloid three-reflection class, the fields
\begin{align*}
    u_{\mathrm{quad}}(x)
    =a_1\frac{x_1x_3}{|x|^5}E_1
     +a_2\frac{x_2x_3}{|x|^5}E_2
\end{align*}
are compatible with the three reflections and also have size $O(|x|^{-3})$. Indeed, $3x_jx_3/|x|^5=\partial_j\partial_3(|x|^{-1})$ for $j=1,2$. In either display, if the coefficients are not both zero, then $r^3|u_{\mathrm{quad}}(r\omega)|$ is a positive constant for $\omega=(1,1,1)/\sqrt 3$. Thus the symmetries alone do not exclude terms of order $|x|^{-3}$ in the linear exterior harmonic problem. We make no assertion that the quadrupole coefficient of a given nonlinear solution is nonzero.
\end{remark}

\section{Variational Decoupling for Finitely Many Distant Colloids}\label{sec:n-colloid-variational-decoupling}
In this section $n\geqslant2$ is fixed and $d\to\infty$. For $d>4$ set
\begin{align*}
    p_i^d=\left(i-\frac{n+1}{2}\right)d e_x,
    \qquad i=1,\ldots,n,
\end{align*}
with center set
\begin{align*}
    \mathcal P_{n,d}:=\{p_1^d,\ldots,p_n^d\}.
\end{align*}
We write
\begin{align*}
    \Omega_{n,d}:=\mathbb R^3\setminus\bigcup_{i=1}^n B_1(p_i^d),
    \qquad
    \Omega_{n,d}^\circ:=\mathbb R^3\setminus\bigcup_{i=1}^n \overline{B_1(p_i^d)}.
\end{align*}
Thus the particles lie on the $x$-axis and consecutive centers are a distance $d$ apart. Introduce
\begin{align*}
    S_x=\operatorname{diag}(-1,1,1),\qquad
    S_y=\operatorname{diag}(1,-1,1),\qquad
    S_z=\operatorname{diag}(1,1,-1).
\end{align*}
The configuration is invariant under these reflections:
\begin{align*}
    S_xp_i^d=p_{n+1-i}^d,
    \qquad
    S_yp_i^d=p_i^d,
    \qquad
    S_zp_i^d=p_i^d.
\end{align*}
Consequently $S_\alpha\mathcal P_{n,d}=\mathcal P_{n,d}$ and $S_\alpha\Omega_{n,d}=\Omega_{n,d}$ for $\alpha=x,y,z$.

Let
\begin{align*}
    e_{r,i}^d(x):=\frac{x-p_i^d}{|x-p_i^d|}.
\end{align*}
The homeotropic datum on the $i$-th particle is
\begin{align*}
    Q_{s,i}^d(x):=s_*\left(e_{r,i}^d(x)\otimes e_{r,i}^d(x)-\frac13I\right),
    \qquad x\in\partial B_1(p_i^d).
\end{align*}
The boundary data are equivariant with respect to the reflections: each reflection either preserves a particle or exchanges it with its reflected partner, and the corresponding tensor datum is transformed by the $\star$ action.

The variational theorem below is formulated in the unrestricted class. We do not assume that an unrestricted minimizer inherits the reflection symmetries of the domain and boundary data. For comparison with Section~\ref{sec:symmetry-quadrupolar-decay}, we also record a reflection-symmetric subclass.

The energy density is
\begin{align*}
    e(Q):=\frac{\varepsilon^2}{2}|\nabla Q|^2+f_B(Q),
\end{align*}
where $f_B\geqslant0$ and $f_B^{-1}(0)=\Ustar$. For any measurable $A\subset\mathbb R^3$ define
\begin{align*}
    \mathcal E_{\Omega_{n,d}}(Q;A):=\int_{A\cap\Omega_{n,d}}e(Q)\,\diff x,
    \qquad
    \mathcal E_{\Omega_{n,d}}(Q):=\mathcal E_{\Omega_{n,d}}(Q;\Omega_{n,d}).
\end{align*}
For the one-colloid exterior domain $\Omega=\mathbb R^3\setminus B_1(0)$, we use
\begin{align*}
    \mathcal E_\Omega(Q;A):=\int_{A\cap\Omega}e(Q)\,\diff x.
\end{align*}
For example,
\begin{align*}
    \mathcal E_\Omega(Q;B_R\setminus B_1)
    =\int_{B_R\setminus B_1}\left[\frac{\varepsilon^2}{2}|\nabla Q|^2+f_B(Q)\right]\diff x.
\end{align*}

Define the unrestricted one-colloid class
\begin{align*}
\mathcal{A}_{\Omega}:=\left\{Q\in H^1_{\mathrm{loc}}(\Omega^\circ;\Szero):
\mathcal E_\Omega(Q)<\infty,
\ Q=Q_\Omega\text{ on }\partial B_1,
\ Q-Q_\infty\in D^{1,2}(\Omega;\Szero)\right\}.
\end{align*}
Set
\begin{align*}
    m_1:=\inf_{Q\in\mathcal{A}_{\Omega}}\mathcal E_\Omega(Q),
    \qquad
    \mathcal M_1:=\{Q\in\mathcal{A}_{\Omega}:\mathcal E_\Omega(Q)=m_1\}.
\end{align*}
The unrestricted $n$-colloid class is
\begin{align*}
\mathcal{A}_{\Omega_{n,d}}
:=\{\, &Q\in H^1_{\mathrm{loc}}(\Omega_{n,d}^\circ;\Szero):
\mathcal E_{\Omega_{n,d}}(Q)<\infty,\\
&Q=Q_{s,i}^d\text{ on }\partial B_1(p_i^d)\text{ for }i=1,\ldots,n,
\quad Q-Q_\infty\in D^{1,2}(\Omega_{n,d};\Szero)\,\}.
\end{align*}
The reflection-symmetric Saturn-ring-type subclass is
\begin{align*}
\mathcal{A}_{\Omega_{n,d}}^{\mathrm{SR}}
:=\{Q\in\mathcal{A}_{\Omega_{n,d}}:S_\alpha\star Q=Q\text{ for }\alpha=x,y,z\}.
\end{align*}
Since the energy, the domain and the boundary data are invariant under the finite reflection group, a minimizer $Q$ over $\mathcal{A}_{\Omega_{n,d}}^{\mathrm{SR}}$ satisfies the Euler--Lagrange equation in $\Omega_{n,d}^\circ$ by symmetric criticality \cite{palais1979principle}. Indeed, averaging any smooth compactly supported interior variation over the group leaves the first variation unchanged. The smooth interior representative satisfies the reflection identities pointwise by continuity. Since $Q-Q_\infty\in L^6$, the exterior rescaling in the proof of Theorem~\ref{thm:S3-symmetry-improved-decay} gives the improved decay for each fixed configuration. The compactness theorem below concerns minimizers in the unrestricted class $\mathcal{A}_{\Omega_{n,d}}$.

Finally define
\begin{align*}
    m_{n,d}:=\inf_{Q\in\mathcal{A}_{\Omega_{n,d}}}\mathcal E_{\Omega_{n,d}}(Q).
\end{align*}
We briefly recall the direct method in the exterior-domain framework of \cite{AlamaBronsardLamy2016}. For one or several colloids, put $F(y)=s_*(y\otimes y-|y|^2I/3)$ and write $p_i$ for the centers. Interpolating radially between $F(x-p_i)$ and $Q_\infty$ on $1<|x-p_i|<3/2$, and taking $Q_\infty$ elsewhere in the exterior, gives a competitor with the required symmetries.

Given a minimizing sequence $Q_j$, fill each ball by $F(x-p_i)$. The traces agree, so the extended maps $\widetilde Q_j$ have uniformly bounded gradients in $L^2(\mathbb R^3)$, and $\widetilde Q_j-Q_\infty$ is uniformly bounded in $L^6(\mathbb R^3)$ by the Sobolev inequality. By local Rellich compactness, a subsequence converges in $L^2_{\mathrm{loc}}$ and almost everywhere, with gradients converging weakly in $L^2$. The limit agrees with the prescribed fillings and retains any imposed symmetries, by a change of variables for each fixed transformation. Fatou's lemma gives the far-field condition. Weak lower semicontinuity of the Dirichlet integral and Fatou's lemma for $f_B$ on the exterior give a minimizer in each class.

By interior regularity these minimizers are smooth in the open exterior. For pointwise statements we use these smooth representatives, with their continuous boundary values given by Dirichlet regularity. In particular, for each $P\in\mathcal M_1$, Theorem~\ref{Far-field Decay} gives the following estimate after we enlarge $C_P$ on a compact annulus if necessary.
\begin{align}\label{eq:one-colloid-one-over-r-input}
    |P(x)-Q_\infty|\leqslant \frac{C_P}{1+|x|}
    \qquad (|x|\geqslant2).
\end{align}
If $P\in\mathcal M_1$ also belongs to $\mathcal{A}_{\Omega}^{\mathrm{SR}}$, it minimizes over that subclass, so the sharper estimate $|P(x)-Q_\infty|\leqslant C_P(1+|x|)^{-3}$ holds for $|x|\geqslant2$ by Theorem~\ref{Quadrupole Decay}. The compactness argument below uses only \eqref{eq:one-colloid-one-over-r-input}.

\subsection{Cut-off functions and admissible superpositions}

We shall use two different cut-off procedures.  The first one truncates a one-colloid profile at a large radius and is used only for the energy upper bound.  The second one is a fixed, local cut-off used to define an exact boundary-compatible superposition.

\begin{lemma}[Truncating a one-colloid minimizer]
\label{lem:one-colloid-tail-truncation}
Let $P\in\mathcal M_1$.  There exist maps $P_R\in\mathcal{A}_{\Omega}$, defined for all sufficiently large $R$, such that
\begin{align*}
        P_R=P \quad\text{in } B_R\setminus B_1,
        \qquad
        P_R=Q_\infty \quad\text{in } \mathbb R^3\setminus B_{2R},
\end{align*}
and
\begin{align*}
        \lim_{R\to\infty}\mathcal E_{\Omega}(P_R)=
        \mathcal E_{\Omega}(P)=m_1.
\end{align*}
\end{lemma}

\begin{proof}
We give the details because this truncation is used repeatedly.  Since $P(x)\to Q_\infty$, for all sufficiently large $R_0$ the image of $P$ in $\{|x|\geqslant R_0\}$ lies in the graph neighborhood of $Q_\infty$ from Section~2.  Hence, for $|x|\geqslant R_0$, we may write
\begin{align*}
        P(x)=Q_\infty+u(x)+\Gamma(u(x))+z(x),
\end{align*}
where
\begin{align*}
        u(x)\in T_{Q_\infty}\mathcal U_*,
        \qquad
        z(x)\in \bigl(T_{Q_\infty}\mathcal U_*\bigr)^\perp,
\end{align*}
and
\begin{align*}
        \Gamma(0)=0,
        \qquad D\Gamma(0)=0,
        \qquad
        |\Gamma(u)|\leqslant C|u|^2,
        \qquad
        |D\Gamma(u)|\leqslant C|u|.
\end{align*}
By the previous far-field estimate, $|u|+|z|\leqslant C_P(1+|x|)^{-1}$.  Moreover, near the vacuum manifold the bulk potential is comparable to the square of the normal error. Thus, for some $c_0,C>0$,
\begin{align}
        c_0|z|^2\leqslant f_B(P)\leqslant C|z|^2
        \qquad \text{for } |x|\geqslant R_0.
        \label{eq:bulk-comparable-to-z}
\end{align}
Indeed, $f_B$ and its gradient vanish at $Q_\infty+u+\Gamma(u)$. By Lemma~\ref{lem:hessian-spectrum} and continuity, the Hessian restricted to the fixed space $N=(T_{Q_\infty}\mathcal U_*)^\perp$ is uniformly positive definite near $Q_\infty$. Taylor's formula along the segment in the direction $z\in N$ gives \eqref{eq:bulk-comparable-to-z}.

Choose a radial function $\theta\in C^\infty([0,\infty))$ satisfying
\begin{align*}
        0\leqslant \theta\leqslant 1,
        \qquad
        \theta(t)=1 \text{ for } t\leqslant 1,
        \qquad
        \theta(t)=0 \text{ for } t\geqslant 2,
        \qquad
        |\theta'|\leqslant C.
\end{align*}
Set $\theta_R(x):=\theta(|x|/R)$.  For $R\geqslant 2R_0$ define
\begin{align*}
        P_R(x):=
        \begin{cases}
        P(x), & 1\leqslant |x|\leqslant R,\\[2mm]
        Q_\infty+\theta_R(x)u(x)+\Gamma(\theta_R(x)u(x))+\theta_R(x)z(x),
        & R<|x|<2R,\\[2mm]
        Q_\infty, & |x|\geqslant 2R.
        \end{cases}
\end{align*}
The definition is smooth across $|x|=R$ and $|x|=2R$ because the middle expression is defined throughout $|x|>R_0$ and agrees with $P$ for $R_0<|x|\leqslant R$ and with $Q_\infty$ for $|x|\geqslant2R$.  It also preserves the strong anchoring boundary condition because $P_R=P$ near $\partial B_1$. Since $P_R$ is smooth on the closed transition annulus and equals $Q_\infty$ outside $B_{2R}$, we have $P_R-Q_\infty\in D^{1,2}(\Omega;\Szero)$ and $P_R\in\mathcal{A}_{\Omega}$.

It remains to prove convergence of the energy.  Since $P_R=P$ on $B_R\setminus B_1$ and $e(P_R)=0$ outside $B_{2R}$, it suffices to estimate the energy of $P_R$ on the annulus
\begin{align*}
        A_R:=B_{2R}\setminus B_R.
\end{align*}
On $A_R$, the derivative bounds for $\Gamma$ imply
\begin{align*}
        |\nabla P_R|
        \leqslant C\left(|\nabla P|+|\nabla\theta_R|(|u|+|z|)\right).
\end{align*}
Indeed, $u=P_T(P-Q_\infty)$, while $z=P_N(P-Q_\infty)-\Gamma(u)$, so $|\nabla u|+|\nabla z|\leqslant C|\nabla P|$ for $R$ large.  Therefore
\begin{align*}
        \int_{A_R}|\nabla P_R|^2
        \leqslant C\int_{A_R}|\nabla P|^2
        +\frac{C}{R^2}\int_{A_R}(|u|^2+|z|^2).
\end{align*}
The first term tends to zero because $P$ has finite energy.  For the second term, the estimate $|u|+|z|\leqslant C_P|x|^{-1}$ gives
\begin{align*}
        \frac{1}{R^2}\int_{A_R}(|u|^2+|z|^2)
        \leqslant \frac{C}{R^2}\int_R^{2R} r^2 r^{-2}\,\diff r
        \leqslant \frac{C}{R}\to0.
\end{align*}
Thus
\begin{align}
        \int_{A_R}|\nabla P_R|^2\to0.
        \label{eq:trunc-grad-annulus-small}
\end{align}

For the bulk term, the tensor
\begin{align*}
        Q_\infty+\theta_R u+\Gamma(\theta_R u)
\end{align*}
lies on $\mathcal U_*$. Hence
\begin{align*}
        \operatorname{dist}(P_R,\mathcal U_*)
        \leqslant
        \left|P_R-\left(Q_\infty+\theta_Ru+\Gamma(\theta_Ru)\right)\right|
        =|\theta_R z|
        \leqslant |z|.
\end{align*}
Since $f_B$ is smooth, vanishes on $\mathcal U_*$, and has positive Hessian in the normal directions, there is a tubular neighborhood of $\mathcal U_*$ in which
\begin{align*}
        f_B(Q)\leqslant C\operatorname{dist}(Q,\mathcal U_*)^2.
\end{align*}
Therefore, for $R$ large,
\begin{align*}
        f_B(P_R)\leqslant C|z|^2.
\end{align*}
Using \eqref{eq:bulk-comparable-to-z},
\begin{align*}
        \int_{A_R} f_B(P_R)
        \leqslant C\int_{A_R}|z|^2
        \leqslant C\int_{A_R}f_B(P)\to0.
\end{align*}
Combining this with \eqref{eq:trunc-grad-annulus-small} and with the finite energy of $P$ gives
\begin{align*}
        \mathcal E_{\Omega}(P_R)
        =\mathcal E_{\Omega}(P;B_R\setminus B_1)+o_R(1)
        \to \mathcal E_{\Omega}(P).
\end{align*}
The lemma follows.
\end{proof}

We next define the exact superposition used in the final statement.  Fix, independently of $d$, a radial function
\begin{align*}
        \eta\in C_c^\infty(B_{3/2}(0)),
        \qquad
        0\leqslant \eta\leqslant 1,
        \qquad
        \eta=1 \text{ in } B_{5/4}(0).
\end{align*}
For each center define
\begin{align*}
        \eta_i^d(x):=\eta(x-p_i^d),
\end{align*}
and, for $d>4$,
\begin{align*}
        \chi_i^d(x):=1-\sum_{j\neq i}\eta_j^d(x).
\end{align*}
The supports of the functions $\eta_i^d$ are pairwise disjoint, so $0\leqslant \chi_i^d\leqslant 1$.  The following properties are used later.

First, for $1\leqslant |x-p_i^d|<5/4$,
\begin{align*}
        \chi_i^d=1,
        \qquad
        \chi_j^d=0 \quad (j\neq i).
\end{align*}
Second, outside $\bigcup_{j=1}^n B_{3/2}(p_j^d)$,
\begin{align*}
        \chi_i^d=1
        \qquad\text{for every }i.
\end{align*}
Third, for every multi-index $\alpha$,
\begin{align*}
        \|\partial^\alpha\chi_i^d\|_{L^\infty}\leqslant C_\alpha,
\end{align*}
with constants independent of $d$.  Finally, $\nabla\chi_i^d$ is supported only in fixed annuli around colloids different from the $i$-th one.  Thus, whenever $x\in\operatorname{supp}\nabla\chi_i^d$, the distance $|x-p_i^d|$ is at least of order $d$.

For $P_1,\ldots,P_n\in\mathcal M_1$, we define
\begin{align}
        U_d[P_1,\ldots,P_n](x)
        :=Q_\infty+
        \sum_{i=1}^n
        \chi_i^d(x)\bigl(P_i(x-p_i^d)-Q_\infty\bigr).
        \label{eq:exact-n-superposition}
\end{align}
Then $U_d[P_1,\ldots,P_n]$ satisfies the correct strong anchoring boundary conditions.  Indeed, all summands except the $k$-th vanish in an exterior collar of $\partial B_1(p_k^d)$, and hence on this sphere
\begin{align*}
        U_d[P_1,\ldots,P_n](x)
        =P_k(x-p_k^d)
        =s_*\left(e_{r,k}^d(x)\otimes e_{r,k}^d(x)-\frac13I\right).
\end{align*}
The cut-off in \eqref{eq:exact-n-superposition} ensures exact boundary matching by removing the contributions from the other profiles near each particle.  Notice that the functions $\chi_{i}^{d}$ are not a partition of unity. They only turn off the $i$-th translated profile near the other colloid boundaries.

By the far-field estimates for the profiles $P_i$ and the support properties of $\chi_i^d$, one also has
\begin{align*}
        U_d[P_1,\ldots,P_n]\in\mathcal{A}_{\Omega_{n,d}}.
\end{align*}
Indeed, the Dirichlet part is finite because $U_d-Q_\infty$ is a finite sum of translates of the $D^{1,2}$ perturbations $P_i-Q_\infty$ plus compactly supported cut-off terms. For the bulk part, $U_d$ is locally bounded up to the particle boundaries. For fixed $d$ and sufficiently large $|x|$, all $\chi_i^d=1$ and $|x-p_i^d|\geqslant |x|/2$. Write
\begin{align*}
        P_i(\cdot-p_i^d)-Q_\infty=u_i+\Gamma(u_i)+z_i,
        \qquad |u_i(x)|\lesssim |x|^{-1},\quad z_i\in L^2(\{|x|>R_d\}),
\end{align*}
where $R_d$ is sufficiently large and the $L^2$ bound follows from \eqref{eq:bulk-comparable-to-z} and finite energy. Set $u:=\sum_i u_i$. Since $\Gamma(0)=D\Gamma(0)=0$, Taylor's formula gives
\begin{align*}
        \sum_i\Gamma(u_i)-\Gamma\left(\sum_i u_i\right)=O(|x|^{-2}).
\end{align*}
Comparing $U_d$ with $Q_\infty+u+\Gamma(u)\in\mathcal U_*$ as in Lemma~\ref{lem:one-colloid-tail-truncation}, we obtain
\begin{align*}
        f_B(U_d)\leqslant C\left(\sum_i|z_i|^2+|x|^{-4}\right),
\end{align*}
which is integrable at infinity. We therefore call $U_d$ an admissible $n$-fold superposition.

\subsection{Energy upper bound}

\begin{proposition}[Upper bound]
\label{prop:n-colloid-upper-bound}
For fixed $n$,
\begin{align*}
        \limsup_{d\to\infty} m_{n,d}\leqslant n m_1.
\end{align*}
\end{proposition}

\begin{proof}
Choose one-colloid minimizers $P_1,\ldots,P_n\in\mathcal M_1$.  By Lemma \ref{lem:one-colloid-tail-truncation}, for every large $R$ there exist truncations $P_{i,R}\in\mathcal{A}_{\Omega}$ such that
\begin{align*}
        P_{i,R}=P_i \text{ in } B_R\setminus B_1,
        \qquad
        P_{i,R}=Q_\infty \text{ outside } B_{2R},
\end{align*}
and
\begin{align*}
        \mathcal E_{\Omega}(P_{i,R})\to m_1
        \qquad\text{as } R\to\infty.
\end{align*}
Fix $R$.  If $d>4R+4$, the shifted supports of $P_{i,R}(\cdot-p_i^d)-Q_\infty$ are pairwise disjoint and do not intersect the boundaries of the other colloids.  Define
\begin{align*}
        V_{d,R}(x):=Q_\infty+
        \sum_{i=1}^n
        \bigl(P_{i,R}(x-p_i^d)-Q_\infty\bigr).
\end{align*}
Because the supports are disjoint, $V_{d,R}$ satisfies the $n$-colloid boundary conditions and belongs to $\mathcal{A}_{\Omega_{n,d}}$.  Moreover, its energy is exactly the sum of the truncated one-colloid energies:
\begin{align*}
        \mathcal E_{\Omega_{n,d}}(V_{d,R})
        =\sum_{i=1}^n\mathcal E_{\Omega}(P_{i,R}).
\end{align*}
Therefore, by minimality,
\begin{align*}
        m_{n,d}\leqslant
        \sum_{i=1}^n\mathcal E_{\Omega}(P_{i,R}).
\end{align*}
Taking $\limsup_{d\to\infty}$ first and then $R\to\infty$ gives
\begin{align*}
        \limsup_{d\to\infty}m_{n,d}
        \leqslant \sum_{i=1}^n m_1=n m_1.
\end{align*}
\end{proof}

\subsection{Local compactness around each colloid}

Let $Q_d\in\mathcal{A}_{\Omega_{n,d}}$ be a minimizer.  By Proposition \ref{prop:n-colloid-upper-bound},
\begin{align}
        \mathcal E_{\Omega_{n,d}}(Q_d)=m_{n,d}\leqslant n m_1+o_d(1).
        \label{eq:uniform-energy-upper-for-minimizers}
\end{align}
In particular, $\int_{\Omega_{n,d}}|\nabla Q_d|^2$ is uniformly bounded. The usual truncation argument gives $|Q_d|\leqslant B:=|Q_\infty|$ uniformly in $d$ (see also \cite{AlamaBronsardLamy2016}). Indeed, for $A\in\Szero$ with $|A|=B$,
\begin{align*}
 f_B(tA)=t^3f_B(A)+(t-1)^2\left(\frac c4 B^4t^2+f_B(0)(2t+1)\right).
\end{align*}
This is strictly increasing for $t\geqslant1$. Projection onto the closed ball of radius $B$ preserves the boundary data, the far-field condition and any imposed symmetries, does not increase the Dirichlet integral, and strictly decreases the bulk energy if $|Q_d|>B$ on a set of positive measure.

\begin{proposition}[Blow-up limits near the colloids]
\label{prop:local-compactness-near-colloids}
Let $d_k\to\infty$ and let $Q_{d_k}$ be minimizers in $\mathcal{A}_{\Omega_{n,d_k}}$. After passing to a subsequence, there exist maps $Q_1,\ldots,Q_n\in\mathcal{A}_{\Omega}$ such that, for each $i=1,\ldots,n$,
\begin{align*}
        Q_{d_k}(p_i^{d_k}+\cdot)\to Q_i
        \qquad\text{in }C^m_{\mathrm{loc}}(\Omega^\circ;\Szero)
\end{align*}
for every integer $m\geqslant0$. The convergence is also smooth up to $\partial B_1$ on compact boundary charts. Each $Q_i$ is a classical solution of the one-colloid Euler--Lagrange system and satisfies the one-colloid strong anchoring boundary condition.
\end{proposition}

\begin{proof}
Fix $i$. Define the translated maps
\begin{align*}
        \widetilde Q_{i,k}(y):=Q_{d_k}(p_i^{d_k}+y).
\end{align*}
For every compact set $K\Subset \Omega^\circ$, the set $p_i^{d_k}+K$ is contained in $\Omega_{n,d_k}^\circ$ for all sufficiently large $k$, because all other particles escape to infinity in the translated coordinates. The energy bound \eqref{eq:uniform-energy-upper-for-minimizers} gives
\begin{align*}
        \int_K |\nabla \widetilde Q_{i,k}|^2\leqslant C_K.
\end{align*}
The uniform $L^\infty$ bound and the equation
\begin{align*}
        -\varepsilon^2\Delta Q_{d_k}+\nabla f_B(Q_{d_k})=0
\end{align*}
give uniform local $C^{m,\alpha}$ estimates, also up to $\partial B_1$ in the translated coordinates. Indeed, on the fixed collar $1<|y|<2$ subtract $F(y)$ from $\widetilde Q_{i,k}$. The difference has zero trace at $|y|=1$ and uniformly bounded Laplacian. Local boundary $W^{2,p}$ estimates with $p>3$ give a uniform $C^{1,\alpha}$ bound on a smaller collar for $0<\alpha<1-3/p$. The higher-order bounds follow by iterating the boundary Schauder estimates, since $\nabla f_B$ is polynomial \cite{GilbargTrudinger2001,Evans2010}. By a diagonal argument over a compact exhaustion, derivative orders and the finitely many centers, a common subsequence converges locally smoothly up to the boundary to classical solutions $Q_i$.

The boundary condition passes to the limit because the translated boundary datum on $\partial B_1$ is exactly
\begin{align*}
        s_*\left(\frac{y}{|y|}\otimes\frac{y}{|y|}-\frac13I\right),
        \qquad |y|=1.
\end{align*}
It remains to verify that $Q_i\in\mathcal{A}_{\Omega}$. First, by Fatou's lemma and the local smooth convergence, for every $R>1$,
\begin{align*}
    \mathcal E_\Omega(Q_i;B_R\setminus B_1)
    \leqslant \liminf_{k\to\infty}
    \mathcal E_{\Omega_{n,d_k}}
    \bigl(Q_{d_k};B_R(p_i^{d_k})\setminus B_1(p_i^{d_k})\bigr)
    \leqslant C.
\end{align*}
Letting $R\to\infty$, monotone convergence gives $\mathcal E_\Omega(Q_i)<\infty$.

Next we verify the far-field condition. Extend $Q_{d_k}-Q_\infty$ inside the $j$-th removed ball by $F(x-p_j^{d_k})-Q_\infty$. Since $n$ is fixed and the boundary data are translates of a fixed smooth datum, the extended maps have uniformly bounded $D^{1,2}(\mathbb R^3)$ seminorm. By the Sobolev inequality in $\mathbb R^3$, they are uniformly bounded in $L^6(\mathbb R^3)$ \cite{AdamsFournier2003}. After translating by $p_i^{d_k}$, we apply Fatou's lemma to obtain
\begin{align*}
    Q_i-Q_\infty\in L^6(\Omega^\circ;\Szero),
    \qquad
    \nabla Q_i\in L^2(\Omega^\circ;(\Szero)^3).
\end{align*}
Hence $Q_i-Q_\infty\in D^{1,2}(\Omega;\Szero)$. Together with the boundary condition and finite energy, this proves $Q_i\in\mathcal{A}_{\Omega}$.
\end{proof}

\subsection{Lower bound and identification of the limits}

\begin{proposition}[Energy lower bound and identification of the limiting profiles]
\label{prop:lower-bound-identification}
For fixed $n$,
\begin{align*}
        \lim_{d\to\infty}m_{n,d}=n m_1.
\end{align*}
Moreover, every blow-up limit $Q_i$ obtained in Proposition~\ref{prop:local-compactness-near-colloids} belongs to $\mathcal M_1$.
\end{proposition}

\begin{proof}
Let $d_k\to\infty$ be arbitrary. First pass to a subsequence realizing $\liminf_{k\to\infty}m_{n,d_k}$, retaining the same notation. By Proposition~\ref{prop:local-compactness-near-colloids}, after passing to a subsequence, there exist blow-up limits $Q_1,\ldots,Q_n\in\mathcal{A}_{\Omega}$. Fix $R>1$ and set
\begin{align*}
        \mathcal C_{i,R}^{d_k}:=B_R(p_i^{d_k})\setminus B_1(p_i^{d_k}).
\end{align*}
For $k$ sufficiently large the sets $\mathcal C_{i,R}^{d_k}$ are pairwise disjoint. By the local smooth convergence, the nonnegativity of the energy density, and lower semicontinuity if one first avoids the boundary and then lets the inner radius decrease to $1$,
\begin{align*}
        \sum_{i=1}^n\mathcal E_\Omega(Q_i;B_R\setminus B_1)
        \leqslant
        \liminf_{k\to\infty}
        \sum_{i=1}^n
        \mathcal E_{\Omega_{n,d_k}}(Q_{d_k};\mathcal C_{i,R}^{d_k}).
\end{align*}
Since the union of the $\mathcal C_{i,R}^{d_k}$ is contained in $\Omega_{n,d_k}$,
\begin{align*}
        \sum_{i=1}^n
        \mathcal E_{\Omega_{n,d_k}}(Q_{d_k};\mathcal C_{i,R}^{d_k})
        \leqslant
        \mathcal E_{\Omega_{n,d_k}}(Q_{d_k})=m_{n,d_k}.
\end{align*}
Therefore
\begin{align*}
        \sum_{i=1}^n\mathcal E_\Omega(Q_i;B_R\setminus B_1)
        \leqslant \liminf_{k\to\infty}m_{n,d_k}.
\end{align*}
Letting $R\to\infty$ and using monotone convergence gives
\begin{align*}
        \sum_{i=1}^n\mathcal E_\Omega(Q_i)
        \leqslant \liminf_{k\to\infty}m_{n,d_k}.
\end{align*}
Because each $Q_i\in\mathcal{A}_{\Omega}$, we have $\mathcal E_\Omega(Q_i)\geqslant m_1$. Hence
\begin{align*}
        n m_1
        \leqslant \sum_{i=1}^n\mathcal E_\Omega(Q_i)
        \leqslant \liminf_{k\to\infty}m_{n,d_k}.
\end{align*}
Since the original sequence was arbitrary, the lower bound and Proposition~\ref{prop:n-colloid-upper-bound} imply
\begin{align*}
        \lim_{d\to\infty}m_{n,d}=n m_1.
\end{align*}
Now take any subsequence giving the blow-up limits in Proposition~\ref{prop:local-compactness-near-colloids}. Since the energies converge to $nm_1$, the same chain of inequalities gives equality throughout. Since each term $\mathcal E_\Omega(Q_i)$ is at least $m_1$, we have $\mathcal E_\Omega(Q_i)=m_1$ for every $i$. Thus $Q_i\in\mathcal M_1$.
\end{proof}

\subsection{Vanishing of the neck energy}

For $R>1$ define the neck region
\begin{align*}
        N_{R,d}:=
        \Omega_{n,d}\setminus\bigcup_{i=1}^n B_R(p_i^d).
\end{align*}

\begin{lemma}[Vanishing neck energy]
\label{lem:neck-energy-vanishes}
For each $d>4$, let $Q_d$ be an unrestricted minimizer. Then
\begin{align*}
        \lim_{R\to\infty}\limsup_{d\to\infty}
        \mathcal E_{\Omega_{n,d}}(Q_d;N_{R,d})=0.
\end{align*}
\end{lemma}

\begin{proof}
Suppose the conclusion fails. Then there exist $\delta>0$, radii $R_j\to\infty$, and separations $d_j\to\infty$ such that
\begin{align*}
    \mathcal E_{\Omega_{n,d_j}}(Q_{d_j};N_{R_j,d_j})\geqslant \delta.
\end{align*}
By Propositions~\ref{prop:local-compactness-near-colloids} and~\ref{prop:lower-bound-identification}, we may pass to a subsequence with limiting profiles $Q_1,\ldots,Q_n\in\mathcal M_1$.

Fix $S>2$. For $j$ sufficiently large, $R_j>S$, and hence $N_{R_j,d_j}\subset N_{S,d_j}$. Therefore
\begin{align*}
    \limsup_{j\to\infty}
    \mathcal E_{\Omega_{n,d_j}}(Q_{d_j};N_{R_j,d_j})
    \leqslant
    \limsup_{j\to\infty}
    \mathcal E_{\Omega_{n,d_j}}(Q_{d_j};N_{S,d_j}).
\end{align*}
Set
\begin{align*}
    \mathcal C_{i,S}^{d_j}:=B_S(p_i^{d_j})\setminus B_1(p_i^{d_j}).
\end{align*}
Using $m_{n,d_j}\to n m_1$ and the lower bound on the core energies, we get
\begin{align*}
\begin{aligned}
    \limsup_{j\to\infty}
    \mathcal E_{\Omega_{n,d_j}}(Q_{d_j};N_{S,d_j})
    &\leqslant n m_1-
    \sum_{i=1}^n\mathcal E_\Omega(Q_i;B_S\setminus B_1)  \\
    &=\sum_{i=1}^n\mathcal E_\Omega(Q_i;\Omega\setminus B_S).
\end{aligned}
\end{align*}
Since each $Q_i\in\mathcal M_1$ has finite energy, the right-hand side tends to zero as $S\to\infty$. This contradicts the lower bound by $\delta$. The lemma follows.
\end{proof}

\subsection{Uniform convergence to the far-field state on the neck}

The preceding lemma gives small energy in the neck.  Since $f_B$ vanishes on the whole vacuum manifold, small bulk energy alone would not force pointwise closeness to $Q_\infty$.  We therefore use the small Dirichlet energy, the far-field condition, and the local convergence to the one-colloid profiles.

\begin{lemma}[Uniform neck closeness]
\label{lem:uniform-neck-closeness}
For each $d>4$, let $Q_d$ be the continuous representative of an unrestricted minimizer. Then
\begin{align*}
        \lim_{R\to\infty}\limsup_{d\to\infty}
        \sup_{N_{2R,d}}|Q_d-Q_\infty|=0.
\end{align*}
\end{lemma}

\begin{proof}
Suppose the conclusion fails. Then for some $\delta>0$ there are radii $R_k\to\infty$, separations $d_k\to\infty$ and points $x_k\in N_{2R_k,d_k}$ with $|Q_{d_k}(x_k)-Q_\infty|\geqslant\delta$. Passing to a subsequence, let $Q_1,\ldots,Q_n\in\mathcal M_1$ be the blow-up limits. For $R\geqslant4$, by the one-colloid far-field estimate \eqref{eq:one-colloid-one-over-r-input},
\begin{align}\label{eq:aiR-def}
        a_R:=\max_{1\leqslant i\leqslant n}
        \sup_{R/2\leqslant |y|\leqslant R}|Q_i(y)-Q_\infty|
        \leqslant \frac{C}{R}\to0.
\end{align}
For fixed $R$, the local convergence near the $i$-th particle gives
\begin{align}\label{eq:annulus-profile-convergence}
        \limsup_{k\to\infty}
        \sup_{R/2\leqslant |y|\leqslant R}
        |Q_{d_k}(p_i^{d_k}+y)-Q_\infty|
        \leqslant a_R.
\end{align}
Let $W_k:=Q_{d_k}-Q_\infty$. Choose $\zeta\in C^\infty([0,\infty))$ with $0\leqslant\zeta\leqslant1$, $\zeta=0$ on $[0,1/2]$, $\zeta=1$ on $[1,\infty)$, and $|\zeta'|\leqslant C$. Set
\begin{align*}
    \psi_{R,k}(x):=\prod_{i=1}^n \zeta\left(\frac{|x-p_i^{d_k}|}{R}\right).
\end{align*}
For fixed $R$ and all sufficiently large $k$, $d_k>4R$, so the balls of radius $R$ are disjoint. Then $\psi_{R,k}=0$ in $\bigcup_i B_{R/2}(p_i^{d_k})$, $\psi_{R,k}=1$ in $N_{R,d_k}$, and $|\nabla\psi_{R,k}|\leqslant C/R$, with $C$ independent of $R$ and $k$.

Extend $\psi_{R,k}W_k$ by zero across the artificial balls $B_{R/2}(p_i^{d_k})$. Since $\psi_{R,k}W_k$ has zero trace on the artificial boundaries and $\nabla\psi_{R,k}\in L^3$, the extension belongs to $D^{1,2}(\mathbb R^3;\Szero)$. By the Sobolev inequality in $\mathbb R^3$,
\begin{align}\label{eq:sobolev-cutoff-neck}
        \|\psi_{R,k}W_k\|_{L^6(\mathbb R^3)}^2
        \leqslant C\int_{\mathbb R^3}|\nabla(\psi_{R,k}W_k)|^2\,\diff x.
\end{align}
The first term in the gradient expansion satisfies
\begin{align*}
        \int |\psi_{R,k}\nabla W_k|^2
        \leqslant \int_{N_{R/2,d_k}}|\nabla Q_{d_k}|^2
        \leqslant C\mathcal E_{\Omega_{n,d_k}}(Q_{d_k};N_{R/2,d_k}),
\end{align*}
whose upper limit as $k\to\infty$ tends to zero as $R\to\infty$ by Lemma~\ref{lem:neck-energy-vanishes}. The cut-off-gradient term is supported in the annuli
\begin{align*}
        A_{i,R}^{d_k}:=\overline{B_R(p_i^{d_k})}\setminus B_{R/2}(p_i^{d_k}).
\end{align*}
Put $b_R=a_R+R^{-1}$. Using \eqref{eq:annulus-profile-convergence}, for fixed $R$ and large $k$,
\begin{align*}
        \sup_{A_{i,R}^{d_k}}|W_k|\leqslant b_R.
\end{align*}
Therefore
\begin{align*}
        \int |W_k|^2|\nabla\psi_{R,k}|^2
        \leqslant \frac{C}{R^2}\sum_{i=1}^n |A_{i,R}^{d_k}|b_R^2
        \leqslant CnR b_R^2.
\end{align*}
By \eqref{eq:aiR-def}, $Rb_R^2\leqslant C/R\to0$. Combining these estimates in \eqref{eq:sobolev-cutoff-neck} gives
\begin{align}\label{eq:L6-neck-small}
        \lim_{R\to\infty}\limsup_{k\to\infty}
        \|Q_{d_k}-Q_\infty\|_{L^6(N_{R,d_k})}=0.
\end{align}

We now upgrade this to $L^\infty$. The uniform $L^\infty$ bound on $Q_{d_k}$ and the equation imply a uniform interior gradient estimate at the centers of unit balls contained in $N_{R,d_k}$. For $R\geqslant4$ this includes all centers in $N_{3R/2,d_k}$. Hence there exists $C_1$ independent of $R$ and $k$ such that
\begin{align*}
        |\nabla Q_{d_k}|\leqslant C_1
        \qquad\text{in }N_{3R/2,d_k}
\end{align*}
for every $R\geqslant4$. Recall that
\begin{align*}
        |Q_{d_k}(x_k)-Q_\infty|\geqslant\delta.
\end{align*}
Set $r_\delta=\min\{1,\delta/(2+2C_1)\}$. Since $B_{r_\delta}(x_k)\subset N_{3R_k/2,d_k}$ for all large $k$, the gradient bound gives
\begin{align*}
        |Q_{d_k}(x)-Q_\infty|\geqslant\frac{\delta}{2}
        \qquad\text{for }x\in B_{r_\delta}(x_k).
\end{align*}
Since $x_k\in N_{2R_k,d_k}$, the ball $B_{r_\delta}(x_k)$ is contained in $N_{R_k,d_k}$ for large $k$. Thus
\begin{align*}
        \|Q_{d_k}-Q_\infty\|_{L^6(N_{R_k,d_k})}^6
        \geqslant \left(\frac{\delta}{2}\right)^6|B_{r_\delta}|.
\end{align*}
On the other hand, for every fixed $S\geqslant4$ and all large $k$ with $R_k>S$, we have $N_{R_k,d_k}\subset N_{S,d_k}$. Hence \eqref{eq:L6-neck-small}, first with fixed $S$ and then letting $S\to\infty$, implies
\begin{align*}
        \|Q_{d_k}-Q_\infty\|_{L^6(N_{R_k,d_k})}\to0,
\end{align*}
which is a contradiction. This proves the lemma.
\end{proof}

\subsection{Global superposition compactness}

Define the set of admissible $n$-fold superpositions
\begin{align*}
        \mathcal S_{n,d}:=
        \left\{
        U_d[P_1,\ldots,P_n]:
        P_i\in\mathcal M_1 \text{ for } i=1,\ldots,n
        \right\},
\end{align*}
where $U_d$ is given by \eqref{eq:exact-n-superposition}.  For a map $Q$ define
\begin{align*}
        \operatorname{dist}_{L^\infty}(Q,\mathcal S_{n,d})
        :=\inf_{U\in\mathcal S_{n,d}}
        \|Q-U\|_{L^\infty(\Omega_{n,d})}.
\end{align*}

\begin{theorem}[Variational decoupling for finitely many distant colloids]
\label{thm:n-colloid-variational-decoupling}
Let $n\geqslant2$ and the cut-off $\eta$ be fixed. For each $d>4$ let $Q_d\in\mathcal{A}_{\Omega_{n,d}}$ be a minimizer of $\mathcal E_{\Omega_{n,d}}$.  Then
\begin{align*}
        m_{n,d}\to n m_1
        \qquad\text{as }d\to\infty.
\end{align*}
Moreover, for every sequence $d_k\to\infty$ there exist a subsequence, not relabeled, and one-colloid minimizers $Q_1,\ldots,Q_n\in\mathcal M_1$ such that
\begin{align*}
        Q_{d_k}(p_i^{d_k}+\cdot)\to Q_i
        \qquad\text{in }C^m_{\mathrm{loc}}(\Omega^\circ;\Szero)
\end{align*}
for every $i=1,\ldots,n$ and every integer $m\geqslant0$. The convergence is smooth up to $\partial B_1$ on compact boundary charts. Moreover,
\begin{align*}
        \left\|Q_{d_k}-U_{d_k}[Q_1,\ldots,Q_n]\right\|_{L^\infty(\Omega_{n,d_k})}
        \to0.
\end{align*}
Consequently, without extracting subsequences,
\begin{align*}
        \operatorname{dist}_{L^\infty}(Q_d,\mathcal S_{n,d})\to0
        \qquad\text{as }d\to\infty.
\end{align*}
If the one-colloid minimizer is unique up to almost everywhere equality in the unrestricted class, say $\mathcal M_1=\{Q_0\}$, then the full family satisfies
\begin{align*}
        \left\|Q_d-U_d[Q_0,\ldots,Q_0]\right\|_{L^\infty(\Omega_{n,d})}
        \to0.
\end{align*}
\end{theorem}

\begin{proof}
The convergence of the minimal energies and the fact that all blow-up limits are one-colloid minimizers follow from Proposition \ref{prop:lower-bound-identification}.  It remains to prove the global $L^\infty$ superposition statement along a subsequence.

Let $d_k\to\infty$ be a sequence along which the local limits $Q_1,\ldots,Q_n\in\mathcal M_1$ exist.  Fix $\delta>0$.  Since each $Q_i(x)\to Q_\infty$, choose $R$ so large that
\begin{align}
        \sup_{|y|\geqslant R}|Q_i(y)-Q_\infty|<\delta
        \qquad\text{for all }i=1,\ldots,n,
        \label{eq:profile-tail-small-for-Linf}
\end{align}
and, by Lemma \ref{lem:uniform-neck-closeness},
\begin{align}
        \limsup_{k\to\infty}
        \sup_{N_{2R,d_k}}|Q_{d_k}-Q_\infty|<\delta.
        \label{eq:actual-map-neck-small}
\end{align}

We split the domain into the core regions
\begin{align*}
        B_{2R}(p_i^{d_k})\setminus B_1(p_i^{d_k}),
        \qquad i=1,\ldots,n,
\end{align*}
and the neck $N_{2R,d_k}$.  On the $i$-th core, the local convergence up to the boundary in Proposition~\ref{prop:local-compactness-near-colloids} gives
\begin{align*}
        Q_{d_k}(p_i^{d_k}+\cdot)\to Q_i
        \qquad\text{uniformly on }\overline{B_{2R}}\setminus B_1.
\end{align*}
For $d_k>2R+3/2$ we have $\chi_i^{d_k}=1$ on this core. For $j\neq i$, the translated profile $Q_j(x-p_j^{d_k})-Q_\infty$ is evaluated at a distance tending to infinity uniformly for $x\in B_{2R}(p_i^{d_k})$, and therefore its contribution to $U_{d_k}[Q_1,\ldots,Q_n]$ tends to zero uniformly.  Hence
\begin{align*}
        \sup_{B_{2R}(p_i^{d_k})\setminus B_1(p_i^{d_k})}
        |Q_{d_k}-U_{d_k}[Q_1,\ldots,Q_n]|\to0
\end{align*}
for each fixed $i$.

On the neck $N_{2R,d_k}$, by \eqref{eq:actual-map-neck-small}, $Q_{d_k}$ is uniformly close to $Q_\infty$.  Also, by \eqref{eq:profile-tail-small-for-Linf},
\begin{align*}
        |U_{d_k}[Q_1,\ldots,Q_n](x)-Q_\infty|
        \leqslant
        \sum_{i=1}^n |Q_i(x-p_i^{d_k})-Q_\infty|
        \leqslant n\delta
\end{align*}
for every $x\in N_{2R,d_k}$ and all large $k$.  Therefore
\begin{align*}
        \limsup_{k\to\infty}
        \sup_{N_{2R,d_k}}
        |Q_{d_k}-U_{d_k}[Q_1,\ldots,Q_n]|
        \leqslant (n+1)\delta.
\end{align*}
Since $\delta>0$ was arbitrary, we obtain
\begin{align*}
        \left\|Q_{d_k}-U_{d_k}[Q_1,\ldots,Q_n]\right\|_{L^\infty(\Omega_{n,d_k})}
        \to0.
\end{align*}

It remains to remove subsequences in the distance-to-superpositions formulation.  Suppose, to the contrary, that there exist $\delta_0>0$ and $d_k\to\infty$ such that
\begin{align*}
        \operatorname{dist}_{L^\infty}(Q_{d_k},\mathcal S_{n,d_k})
        \geqslant \delta_0.
\end{align*}
By the subsequential result just proved, after passing to a further subsequence there exist $Q_1,\ldots,Q_n\in\mathcal M_1$ such that
\begin{align*}
        \left\|Q_{d_k}-U_{d_k}[Q_1,\ldots,Q_n]\right\|_{L^\infty(\Omega_{n,d_k})}
        \to0.
\end{align*}
But $U_{d_k}[Q_1,\ldots,Q_n]\in\mathcal S_{n,d_k}$, contradicting the lower bound by $\delta_0$.  Hence
\begin{align*}
        \operatorname{dist}_{L^\infty}(Q_d,\mathcal S_{n,d})\to0.
\end{align*}
If $\mathcal M_1=\{Q_0\}$, all continuous representatives of one-colloid minimizers agree in the open exterior and have the same prescribed boundary values. Thus the set $\mathcal S_{n,d}$ consists of the single element $U_d[Q_0,\ldots,Q_0]$, and the final assertion follows immediately.
\end{proof}

\begin{remark}
The symmetry-improved exterior argument of Section~\ref{sec:symmetry-quadrupolar-decay} applies more generally to the exterior of any compact obstacle invariant under $S_x,S_y,S_z$, provided the smooth finite-energy solution itself is equivariant under these reflections and tends to $Q_\infty$. Indeed, enclosing the obstacle in $B_{L_0}$ and setting $q(y)=Q(L_0y)$ reduces the argument to $|y|>1$ with parameter $\varepsilon/L_0$. The variational decoupling theorem of the present section concerns a fixed number of equally spaced unit balls on a line.
\end{remark}

\begin{remark}[Role of the far-field rates]
The proof above uses only the one-colloid estimate $|P-Q_\infty|\leqslant C(1+|x|)^{-1}$, together with finite energy and smooth convergence on compact sets. If each limiting one-colloid profile is independently known to belong to the single-colloid Saturn-ring symmetry class, then Theorem~\ref{thm:S3-symmetry-improved-decay} gives the sharper $O(|x|^{-3})$ decay for that profile. The three coordinate reflections in the recentered variables are also sufficient by the same exterior argument. The reflection $S_x$ exchanges the centers $p_i^d$ and $p_{n+1-i}^d$. When these centers are distinct, global equivariance under $S_x$ relates two recentered profiles and does not by itself give a reflection identity for either profile separately. The sharper profile decay is not needed for the compactness theorem.
\end{remark}

\begin{remark}[Fixed $n$ versus growing $n$]
The theorem is stated for fixed $n$. If the number of colloids is allowed to grow with $d$, the estimates above need not be uniform in $n$. For example, for particles on a line with spacing $d$, the sum of the inverse cubes of their mutual distances is
\begin{align*}
        d^{-3}\sum_{1\leqslant i<j\leqslant n}\frac{1}{|i-j|^3}
        \sim \left(\sum_{\ell=1}^{\infty}\ell^{-3}\right)n d^{-3}\qquad(n\to\infty).
\end{align*}
This elementary estimate alone gives no bound on the actual interaction error. We make no assertion for growing $n$.
\end{remark}

\section*{Declarations}
\begin{itemize}
\item \noindent \textbf{Funding.} Y. Yu is partially supported by Hong Kong RGC grants 14303723, 14306622, and 14304821.
\item \noindent \textbf{Conflict of interest.} The authors declare that they have no conflict of interest.
\item \noindent \textbf{Formal verification.} Theorems~\ref{Far-field Decay}, \ref{Quadrupole Decay} and~\ref{thm:main-n-colloid-decoupling} have been formalized in Lean~4 using mathlib. The ancillary files contain the source code and build instructions. Some formal proofs differ from those given here.
\end{itemize}

\bibliographystyle{amsplain}
\bibliography{references}

\end{document}